\documentclass{article}
\usepackage{arxiv}
\renewcommand{\headeright}{}
\renewcommand{\undertitle}{}
\usepackage[T1]{fontenc}
\usepackage{amsmath,amssymb,amsthm}
\usepackage{mathtools}
\usepackage{hyperref}
\hypersetup{colorlinks=true,linkcolor=blue,citecolor=blue,urlcolor=blue}
\usepackage{microtype}

\theoremstyle{plain}
\newtheorem{theorem}{Theorem}[section]
\newtheorem{proposition}[theorem]{Proposition}
\newtheorem{lemma}[theorem]{Lemma}
\newtheorem{corollary}[theorem]{Corollary}
\theoremstyle{definition}
\newtheorem{definition}[theorem]{Definition}
\newtheorem{example}[theorem]{Example}
\newtheorem{problem}[theorem]{Problem}
\theoremstyle{remark}
\newtheorem{remark}[theorem]{Remark}

\newcommand{\R}{\mathbb{R}}
\newcommand{\Q}{\mathbb{Q}}
\newcommand{\U}{\mathcal{U}}
\newcommand{\dS}{d_S}
\newcommand{\cA}{\mathcal{A}}
\newcommand{\cB}{\mathcal{B}}
\newcommand{\Xh}{\widehat{X}}
\newcommand{\Uh}{\widehat{\U}}
\newcommand{\Dst}{D^{\ast}}
\newcommand{\cl}{\operatorname{cl}}

\title{Oriented quasi-uniform spaces and a characterization of the real line}
\author{
  Athanasios Andrikopoulos \\
  Department of Computer Engineering and Informatics\\
  University of Patras, 26504 Patras, Greece\\
  \texttt{aandriko@upatras.gr}
}
\date{}

\begin{document}
\maketitle

\begin{abstract}
We introduce oriented quasi-uniform spaces: quasi-uniform spaces
carrying a linear order whose graph is an entourage and which have a
base of order-convex subsets of this graph. We compute the
$\Lambda$-completion of $T_1$ oriented quasi-uniform spaces, in the
sense of the non-symmetric completion theory of \cite{AG25}: the
$\Lambda$-cuts of each such space are precisely its points and its $\U$-close Dedekind
gaps, and the quasi-uniformity of the completion is described
explicitly. For $T_1$ oriented chainable spaces, $\Lambda$-completeness
is equivalent to Dedekind completeness of the underlying order, and,
since these spaces are quiet, also to completeness in the sense of
Doitchinov. In particular, the
$\Lambda$-completion of the rationals with the Sorgenfrey quasi-metric
$\dS$ is $(\R,\dS)$, although $(\Q,\dS)$ is bicomplete. As applications,
combined with Cantor's order characterization of $\R$, we obtain
quasi-uniform characterizations of linear continua and of the real
line: a non-empty space is homeomorphic to $\R$ if and only if
its topology is the meet $\tau(\U)\wedge\tau(\U^{-1})$ for an oriented,
$T_1$, chainable, $\Lambda$-complete quasi-uniformity $\U$ whose order
has no end points, and this meet is separable. Separability cannot be
omitted, and its replacement by the countable chain condition yields a
statement equivalent to Suslin's Hypothesis. By contrast, for the
Pervin quasi-uniformity of the lower topology on $\Q$, whose
symmetrization induces the Sorgenfrey topology $\tau(\dS)$, the
$\Lambda$-cuts form a split extended
real line and the meet topology of the completion is indiscrete. We
also relate these results to the Thron--Zimmerman characterization of
order topologies.
\end{abstract}



% ---------------------------------------------------------------------
\section{Introduction}
% ---------------------------------------------------------------------

Characterizations of the real line by cut points go back to Ward \cite{W},
Kleiber \cite{Kl} and Franklin--Krishnarao \cite{FK}. Thron and Zimmerman
\cite{TZ} showed that a $T_1$ topology is an order topology exactly
when it is the supremum of two minimal $T_0$ topologies whose
specialization orders are then mutually inverse linear orders; for
other characterizations of orderable spaces see Eilenberg \cite{Ei},
van Dalen and Wattel \cite{DW} and Lutzer \cite{Lu}. The
conditions $T_1$, separable, connected and ``every point is a strong
cut point'' do not characterize $\R$. The example of Franklin and Krishnarao \cite{FK} and the
simpler space $\R_K$ (Example~\ref{ex:RK}) are Hausdorff, separable and
connected, and every point of each is a strong cut point, yet neither
is regular. Moreover, the natural strategy of producing, from these
hypotheses, a quasi-uniformity with linear specialization order and
then applying the Thron--Zimmerman theorem cannot work: by
Lemma~\ref{lem:cut}, the existence of such a quasi-uniformity already
imposes strong topological restrictions, so it cannot be derived from
$T_1$ and connectedness alone.

In this paper we take a different route: we start from a countable
dense ``skeleton'' carrying a non-symmetric structure and recover $\R$
by completion. Several completion theories for quasi-uniform spaces are
available: the bicompletion \cite{FL}, Doitchinov's completion of quiet
spaces \cite{D88,D91}, De\'ak's bitopological approach \cite{De1,De2},
and the completions of \cite{A04,AG22} (see the surveys
\cite{K,K02}); the
$\Lambda$-completion of \cite{AG25} unifies them. All $T_1$ oriented
spaces considered here are quiet (Proposition~\ref{rem:doitchinov}), so
Doitchinov's completion is also defined for them; the
$\Lambda$-completion has the advantage of a direct description by cuts,
which we exploit below, and it is defined for every quasi-uniform
space. That
$(\Q,\dS)$ is bicomplete while a non-symmetric completion should
recover $\R$ was already remarked, without proof and for the
completion constructed there, in \cite[Sect.~5]{AG22}; here we
prove this for the $\Lambda$-completion, for every $D\subseteq\R$ in
place of $\Q$, and in the general setting of oriented spaces. A
comparison of the $\Lambda$-completion with the $\delta$- and
$\mathcal{U}$-completions of \cite{AG22} on oriented spaces is not
attempted here. For our purpose the
completion must detect gaps that are approached from one side by nets
and from the other side by conets. The bicompletion does not: under the
symmetrization, $(\Q,\dS)$ is uniformly discrete and hence bicomplete.
The $\Lambda$-completion does. Its points are $\Lambda$-cuts, that is,
pairs consisting of a maximal class of nets and the maximal class of
their conets, and its notion of completeness requires the nets and the
conets of a cut to converge to one and the same point, the nets in
$\tau(\U)$ and the conets in $\tau(\U^{-1})$.

We stress that, once the order is part of the data, the
characterization of $\R$ in Theorem~\ref{thm:char} rests on the
classical order characterization of $\R$ due to Cantor \cite{Ca}: the
point is that Dedekind completeness of the order, which is the
decisive hypothesis there, is \emph{equivalent} to a completeness
property of the quasi-uniformity, namely $\Lambda$-completeness
(Theorem~\ref{cor:lcompl-oriented}). The main contribution of the paper
is therefore the explicit computation of the $\Lambda$-completion of
oriented spaces (Proposition~\ref{prop:classif} and
Theorem~\ref{thm:oriented}), which shows that the $\Lambda$-completion
reproduces Dedekind completion.

The notion of an oriented quasi-uniformity
(Definition~\ref{def:oriented}) is introduced here. It requires the
graph of a linear order to be an entourage, and the quasi-uniformity to
have a base of order-convex subsets of this graph; its prototype is the
quasi-uniformity of the Sorgenfrey quasi-metric on $\R$
(Example~\ref{ex:sorg-oriented}). It should not be confused with
Nachbin's ordered spaces \cite{Na}, where the order is the intersection
of all entourages.

\textbf{Main results and organization.} Section~\ref{sec:prelim}
recalls the necessary notions.
\begin{itemize}
\item Sections~\ref{sec:sorg}--\ref{sec:sorgcompl} treat subsets
$D\subseteq\R$ with the Sorgenfrey quasi-metric. The
$\Lambda$-completion of $(D,\dS)$ is $(\Dst,\dS)$, where $\Dst$
consists of $D$ and the two-sided accumulation points of $D$
(Theorem~\ref{thm:main}). It equals $(\R,\dS)$ if and only if $D$ is
dense (Corollary~\ref{cor:dense}), whereas every $(D,\dS)$ is
bicomplete (Proposition~\ref{prop:bicomplete}). No points $\pm\infty$
are added.
\item Section~\ref{sec:cut} shows that a linear specialization order
forces cut points (Lemma~\ref{lem:cut}) and recalls why cut points
alone do not characterize $\R$ (Example~\ref{ex:RK}).
\item Section~\ref{sec:char} contains the characterization of $\R$
(Theorem~\ref{thm:char}) and shows that none of its hypotheses can be
omitted; in particular, bicompleteness cannot replace
$\Lambda$-completeness, and the separation condition (T)
($\bigcap\U=\Delta$) cannot be omitted either.
\item Section~\ref{sec:skula} gives the bitopological picture.
Removing the orientation entourage from $\U$ yields a quasi-uniformity
$\U^\flat$ with linear specialization order whose two topologies are
the minimal $T_0$ topologies of Thron and Zimmerman; the topologies of
$\U$ are their Skula topologies (Theorem~\ref{thm:flat}). The Pervin
quasi-uniformity of $\tau_L$ reaches the same topology
$\operatorname{Sk}(\tau_L)=\tau(\dS)$ through its symmetrization, but it has
$\Lambda$-cuts at $\pm\infty$ (Proposition~\ref{prop:pervin}); in fact its
$\Lambda$-cuts form a split extended real line, and the meet topology
of its completion is indiscrete (Theorem~\ref{thm:pervin-cuts},
Corollary~\ref{cor:pervin-indiscrete}).
\item Section~\ref{sec:skeleton} computes the $\Lambda$-completion of
an arbitrary oriented $T_1$ quasi-uniform space: the $\Lambda$-cuts are
exactly the points and the close Dedekind gaps
(Proposition~\ref{prop:classif}, Theorem~\ref{thm:oriented}). This
yields the equivalence of $\Lambda$-completeness and Dedekind
completeness for chainable spaces (Theorem~\ref{cor:lcompl-oriented}),
a quasi-uniform characterization of linear continua
(Theorem~\ref{thm:continua}), which shows that separability cannot be
omitted in Theorem~\ref{thm:char} and that its replacement by the
countable chain condition is equivalent to Suslin's Hypothesis, and a
Cantor-type theorem (Theorem~\ref{thm:skeleton},
Corollary~\ref{cor:skeleton}): for every non-empty countable,
oriented, $T_1$, chainable space without end points, the meet of the
two topologies of its $\Lambda$-completion is homeomorphic to $\R$.
\end{itemize}
Section~\ref{sec:open} lists open problems.

% ---------------------------------------------------------------------
\section{Preliminaries}\label{sec:prelim}
% ---------------------------------------------------------------------

For a quasi-uniformity $\U$ on $X$ we write $\U^{-1}$ for the conjugate,
$\U^{\ast}=\U\vee\U^{-1}$ for the symmetrization, $\tau(\U)$ for the
induced topology ($U[x]$, $U\in\U$, is a neighbourhood base at $x$),
and $\bigcap\U$ for the specialization preorder. A net $(x_a)$
\emph{$\tau(\U)$-converges} to $x$ when $(x,x_a)\in U$ eventually, for
every $U\in\U$. It \emph{$\tau(\U^{-1})$-converges} to $x$ when
$(x_a,x)\in U$ eventually, for every $U\in\U$. ``Eventually'' means for
all indices beyond some index.

\subsection{The Sorgenfrey quasi-metric}
For quasi-metrics and asymmetric structures in general see
\cite{Co,K}. On $\R$ put
\[
\dS(x,y)=\begin{cases} y-x, & x\le y,\\ 1, & x>y.\end{cases}
\]
For $0<\varepsilon<1$ let $U_\varepsilon=\{(x,y):\dS(x,y)<\varepsilon\}
=\{(x,y): x\le y<x+\varepsilon\}$. Then $U_\varepsilon[x]=[x,x+\varepsilon)$,
so $\tau(\dS)$ is the Sorgenfrey topology. Also
$U_\varepsilon^{-1}[x]=(x-\varepsilon,x]$, so $\tau(\dS^{-1})$ is the
left Sorgenfrey topology. For $D\subseteq\R$ we keep the notation $\dS$
and $U_\varepsilon$ for the restrictions to $D$.

\begin{remark}\label{rem:meet}
$\tau(\dS)\vee\tau(\dS^{-1})$ is discrete, since
$[x,x+\varepsilon)\cap(x-\varepsilon,x]=\{x\}$. On the other hand,
$\tau(\dS)\wedge\tau(\dS^{-1})$ is the usual topology of $\R$: a set
that contains $[x,x+\varepsilon)$ and $(x-\varepsilon',x]$ around each
of its points contains $(x-\varepsilon',x+\varepsilon)$.
\end{remark}

\subsection{\texorpdfstring{$\Lambda$}{Λ}-cuts}
We recall the notions of \cite{AG25} needed here. Let $(X,\U)$ be a
quasi-uniform space. Following Doitchinov, a net $(y_\beta)_{\beta\in B}$
is a \emph{conet} of $(x_a)_{a\in A}$ if for every $U\in\U$ there are
$a_U\in A$ and $\beta_U\in B$ with $(y_\beta,x_a)\in U$ whenever
$a\ge a_U$ and $\beta\ge\beta_U$.

\begin{definition}[{\cite[Def.~3.5]{AG25}}]\label{def:cut}
A pair $\xi=(\cA_\xi,\cB_\xi)$ of non-empty families of nets,
$\cA_\xi=\{(x_{\lambda(i)})_{\lambda(i)\in\Lambda_i}: i\in I\}$ and
$\cB_\xi=\{(y_{\mu(j)})_{\mu(j)\in M_j}: j\in J\}$, is a
\emph{$\Lambda$-cut} if:
\begin{enumerate}
\item[(1)] for every $U\in\U$ there are \emph{extreme indices}
$\lambda_U(i)\in\Lambda_i$ $(i\in I)$ and $\mu_U(j)\in M_j$ $(j\in J)$
such that
 \begin{enumerate}
 \item[(a)] $(y_{\mu(j)},x_{\lambda(i)})\in U$ whenever
 $\lambda(i)\ge\lambda_U(i)$ and $\mu(j)\ge\mu_U(j)$, for all
 $(i,j)\in I\times J$. We write $\cA^{\xi}_U$ and $\cB^{\xi}_U$ for the
 sets of all terms $x_{\lambda(i)}$ with $\lambda(i)\ge\lambda_U(i)$ and
 all terms $y_{\mu(j)}$ with $\mu(j)\ge\mu_U(j)$, respectively;
 \item[(b)] if $\lambda(i)\ge\lambda_U(i)$ then for every $W\in\U$ there
 is $x'\in\cA^\xi_W$ with $(x',x_{\lambda(i)})\in U$. Dually, if
 $\mu(j)\ge\mu_U(j)$ then for every $W\in\U$ there is
 $y'\in\cB^\xi_W$ with $(y_{\mu(j)},y')\in U$;
 \end{enumerate}
\item[(2)] (maximality) $\cA_\xi$ consists of \emph{all} nets having
every member of $\cB_\xi$ as a conet, and $\cB_\xi$ consists of
\emph{all} nets that are conets of every member of $\cA_\xi$.
\end{enumerate}
\end{definition}

To every $x\in X$ corresponds the $\Lambda$-cut $\varphi(x)$. Its first
class consists of all nets that $\tau(\U)$-converge to $x$, and its
second class of all nets that $\tau(\U^{-1})$-converge to $x$
\cite[Def.~3.6, Prop.~3.4]{AG25}. The space is \emph{$\Lambda$-complete}
\cite[Def.~3.7]{AG25} if (1) every net in the first class of a
$\Lambda$-cut $\tau(\U)$-converges, and (2) for each $\Lambda$-cut there is a
single point to which all nets of its first class $\tau(\U)$-converge
and all nets of its second class $\tau(\U^{-1})$-converge.

For the construction of the $\Lambda$-completion we use from
\cite{AG25} only the definitions recalled in this subsection, the fact that each $\varphi(x)$ is a $\Lambda$-cut
\cite[Prop.~3.4]{AG25}, and the fact that the sets $\Uh$ defined below
form a base of a quasi-uniformity \cite[Prop.~3.8]{AG25}; all other
arguments are given in full.

Let $\Xh$ denote the set of all $\Lambda$-cuts and let $\U_0$ be a base
of $\U$. For $U\in\U_0$, a pair $(\xi,\eta)$ of $\Lambda$-cuts belongs to
$\Uh$ \cite[Def.~3.8]{AG25} if either
\begin{enumerate}
\item[(i)] $\cA_\eta\subseteq\cA_\xi$, or
\item[(ii)] for each $W\in\U$ there is $x_W\in\cA^\xi_W$ such that, for
every $(x_{\lambda(i)})\in\cA_\eta$, $(x_W,x_{\lambda(i)})\in U$
eventually.
\end{enumerate}
The sets $\Uh$, $U\in\U_0$, form a base of a quasi-uniformity $\Uh$ on
$\Xh$ \cite[Prop.~3.8]{AG25}. The space $(\Xh,\Uh)$ is the
\emph{$\Lambda$-completion} of $(X,\U)$ \cite[Thm.~3.1]{AG25}.

% ---------------------------------------------------------------------
\section{Conets and \texorpdfstring{$\Lambda$}{Λ}-cuts in Sorgenfrey subspaces of \texorpdfstring{$\R$}{R}}\label{sec:sorg}
% ---------------------------------------------------------------------

Throughout this section, $D$ is a non-empty subset of $\R$ with the
quasi-metric $\dS$, and $U_\varepsilon$ $(0<\varepsilon<1)$ is the base
of $\U_{\dS}$.

\begin{lemma}\label{lem:conet}
Let $(x_a)_{a\in A}$ and $(y_\beta)_{\beta\in B}$ be nets in $D$. Then
$(y_\beta)$ is a conet of $(x_a)$ if and only if there is $s\in\R$ such
that
\begin{enumerate}
\item $x_a\to s$ and $y_\beta\to s$ in the usual topology of $\R$, and
\item $x_a\ge s$ eventually and $y_\beta\le s$ eventually.
\end{enumerate}
In particular, the real number $s$ is uniquely determined by $(x_a)$
alone and also by $(y_\beta)$ alone.
\end{lemma}

\begin{proof}
($\Leftarrow$) Given $\varepsilon$, choose $a_\varepsilon$ and
$\beta_\varepsilon$ with $x_a\in[s,s+\varepsilon/2)$ for
$a\ge a_\varepsilon$ and $y_\beta\in(s-\varepsilon/2,s]$ for
$\beta\ge\beta_\varepsilon$. Then $y_\beta\le x_a<y_\beta+\varepsilon$,
so $(y_\beta,x_a)\in U_\varepsilon$.

($\Rightarrow$) For $\varepsilon\in(0,1)$, let $a_\varepsilon$ and
$\beta_\varepsilon$ be such that $y_\beta\le x_a<y_\beta+\varepsilon$
for $a\ge a_\varepsilon$ and $\beta\ge\beta_\varepsilon$. Fixing
$\beta\ge\beta_\varepsilon$, we get that
$\{x_a:a\ge a_\varepsilon\}\subseteq[y_\beta,y_\beta+\varepsilon)$. So
$(x_a)$ is Cauchy for the usual metric and converges to some $s\in\R$.
Symmetrically, $(y_\beta)$ converges to some $s'$. Letting
$a,\beta\to\infty$ in $y_\beta\le x_a<y_\beta+\varepsilon$ gives
$s'\le s\le s'+\varepsilon$ for every $\varepsilon$, hence $s=s'$.
Finally, fix $\varepsilon$ and $a\ge a_\varepsilon$. For all
$\beta\ge\beta_\varepsilon$ we have $y_\beta\le x_a$, and letting
$\beta\to\infty$ gives $s\le x_a$. Similarly $y_\beta\le s$ for
$\beta\ge\beta_\varepsilon$.
\end{proof}

\begin{definition}
For $s\in\R$ let $\cA_s$ be the family of nets in $D$ that converge to
$s$ (usual topology) and are eventually $\ge s$. Let $\cB_s$ be the
family of nets in $D$ that converge to $s$ and are eventually $\le s$.
Put
\[
\Dst=\{s\in\R:\ \cA_s\neq\emptyset\neq\cB_s\}
=\{s: s\in\cl(D\cap[s,\infty))\cap\cl(D\cap(-\infty,s])\}.
\]
Equivalently, $\Dst$ is $D$ together with the points of $\R\setminus D$
that are accumulation points of $D$ from both sides.
\end{definition}

\begin{remark}\label{rem:increasing}
By Lemma~\ref{lem:conet}, a strictly increasing net with limit $s$
has no conet. Likewise, a sequence tending to $\pm\infty$ has no
conet. Nets in a first class therefore approach their limit from above,
and conets approach it from below.
\end{remark}

\begin{proposition}\label{prop:cuts}
The $\Lambda$-cuts of $(D,\dS)$ are exactly the pairs
$\xi_s=(\cA_s,\cB_s)$ with $s\in\Dst$, and $\xi_s\neq\xi_t$ for
$s\neq t$. Moreover $\varphi(q)=\xi_q$ for every $q\in D$.
\end{proposition}

\begin{proof}
\emph{Step 1: $\xi_s$ is a $\Lambda$-cut for $s\in\Dst$.} Both classes
are non-empty by the definition of $\Dst$. It suffices to define
extreme indices for $U_{2^{-n}}$, $n\ge1$. For a general $U\in\U$, take
those of the least $n$ with $U_{2^{-n}}\subseteq U$. Let
$\varepsilon_n=2^{-n}$. Choose inductively, using directedness,
$\lambda_n(i)\ge\lambda_{n-1}(i)$ with
$x_{\lambda(i)}\in[s,s+\varepsilon_n/2)$ for
$\lambda(i)\ge\lambda_n(i)$. Choose $\mu_n(j)\ge\mu_{n-1}(j)$ with
$y_{\mu(j)}\in(s-\varepsilon_n/2,s]$ for $\mu(j)\ge\mu_n(j)$.

(1a) follows as in Lemma~\ref{lem:conet}($\Leftarrow$). For (1b), let
$\lambda(i)\ge\lambda_n(i)$, so $x:=x_{\lambda(i)}\in[s,s+\varepsilon_n/2)$,
and let $W\in\U$. If $x=s$ then $s\in D$, and the constant net $(s)$
belongs to $\cA_s$. Hence $s\in\cA^{\xi}_W$, and $(s,x)=(x,x)\in
U_{\varepsilon_n}$. If $x>s$, the tail of the net $(x_{\lambda(i)})$
beyond its extreme index for $W$ lies in $\cA^\xi_W$, converges to $s$
and is eventually $\ge s$. So it contains a term $x'$ with
$s\le x'\le x$.
Then $0\le x-x'<\varepsilon_n/2$, i.e.\ $(x',x)\in U_{\varepsilon_n}$.
The dual half of (1b) is symmetric.

(2) Let $(x_a)$ be a net having every member of $\cB_s$ as a conet.
Since $\cB_s\neq\emptyset$, Lemma~\ref{lem:conet} applied to one such
conet shows that $(x_a)\in\cA_s$. Conversely, every member of $\cA_s$
has every member of $\cB_s$ as a conet, by Lemma~\ref{lem:conet}. The
same argument works for $\cB_s$.

\emph{Step 2: every $\Lambda$-cut is some $\xi_s$.} Let
$\xi=(\cA,\cB)$ be a $\Lambda$-cut and pick $(x_a)\in\cA$,
$(y_\beta)\in\cB$. By (1a), $(y_\beta)$ is a conet of $(x_a)$. By
Lemma~\ref{lem:conet}, both nets determine the same $s$, and
$(x_a)\in\cA_s$, $(y_\beta)\in\cB_s$; thus $s\in\Dst$. Every other
member of $\cA$ has $(y_\beta)$ as a conet, so it also lies in $\cA_s$.
Hence $\cA\subseteq\cA_s$, and likewise $\cB\subseteq\cB_s$. Conversely,
every member of $\cA_s$ has every member of $\cB\subseteq\cB_s$ as a
conet. By maximality (2), $\cA_s\subseteq\cA$. Similarly
$\cB_s\subseteq\cB$.

\emph{Step 3.} If $s\neq t$ then $\cA_s\cap\cA_t=\emptyset$, by
uniqueness of usual limits. Finally, for $q\in D$, a net
$\tau(\dS)$-converges to $q$ if and only if it lies eventually in
$[q,q+\varepsilon)$ for each $\varepsilon$, i.e.\ if and only if it
belongs to $\cA_q$. Dually, the nets that $\tau(\dS^{-1})$-converge to
$q$ form $\cB_q$. Hence $\varphi(q)=\xi_q$.
\end{proof}

\begin{remark}
As in \cite{AG25}, the classes $\cA_s$ and $\cB_s$ are proper classes if
nets with arbitrary index sets are admitted. One may restrict to index
sets of a fixed, sufficiently large cardinality, as in \cite{AG25};
this bound must also cover the directed sets indexed by $\U$ used
there and the directed sets $L\times R$ used in
Sections~\ref{sec:char} and~\ref{sec:skeleton}. The same applies to
the classes $\cA_H$ and $\cB_H$ of Section~\ref{sec:skula}. None of the
arguments depends on this choice.
\end{remark}

% ---------------------------------------------------------------------
\section{The \texorpdfstring{$\Lambda$}{Λ}-completion of \texorpdfstring{$(D,\dS)$}{(D,dS)}}\label{sec:sorgcompl}
% ---------------------------------------------------------------------

\begin{theorem}\label{thm:main}
Let $D\subseteq\R$ be non-empty. The map $\iota:\Dst\to\widehat{D}$,
$\iota(s)=\xi_s$, is a bijection extending $\varphi$. For every
$0<\varepsilon<1$,
\[
\{(s,t):\dS(s,t)<\varepsilon\}\ \subseteq\ (\iota\times\iota)^{-1}
\bigl(\widehat{U_\varepsilon}\bigr)\ \subseteq\
\{(s,t):\dS(s,t)\le\varepsilon\}.
\]
Consequently $\iota$ is a quasi-uniform isomorphism of $(\Dst,\dS)$
onto the $\Lambda$-completion $(\widehat{D},\widehat{\U_{\dS}})$.
\end{theorem}

\begin{proof}
Bijectivity and $\iota|_D=\varphi$ are Proposition~\ref{prop:cuts}. Fix
$\varepsilon$ and $s,t\in\Dst$, and write $\xi=\xi_s$, $\eta=\xi_t$.

\emph{A property of $\cA^\xi_W$.} Let $W=U_\delta$ and
$x\in\cA^\xi_W$. For any admissible choice of extreme indices,
condition (1a) gives $y\le x<y+\delta$ for all $y\in\cB^\xi_W$. Take any
member of $\cB_s$; its terms lying in $\cB^\xi_W$ form a tail of it,
which converges to $s$ and contains terms $y\le s$. From $y\le x$ for
all these terms we get $s\le x$, and from $x<y+\delta$ for a term
$y\le s$ we get $x<s+\delta$. Hence
\begin{equation}\label{eq:tail}
\cA^\xi_{U_\delta}\subseteq[s,s+\delta).
\end{equation}

\emph{First inclusion.} Let $s\le t<s+\varepsilon$. If $t=s$, then (i)
of the definition of $\Uh$ holds. Suppose $s<t$ and let $W\in\U$. Take
any net of $\cA_s$. Its tail in $\cA^\xi_W$ converges to $s<t$ and is
eventually $\ge s$, so it contains a term $x_W$ with $s\le x_W<t$. Let
$(x_\lambda)\in\cA_t$. Since $x_W+\varepsilon-t\ge s+\varepsilon-t>0$, we
eventually have $t\le x_\lambda<x_W+\varepsilon$. Thus
$x_W\le x_\lambda<x_W+\varepsilon$, i.e.\
$(x_W,x_\lambda)\in U_\varepsilon$ eventually. So (ii) holds and
$(\xi_s,\xi_t)\in\widehat{U_\varepsilon}$.

\emph{Second inclusion.} Let $(\xi_s,\xi_t)\in\widehat{U_\varepsilon}$.
If (i) holds then $\cA_t\subseteq\cA_s$, and so $t=s$ by
Proposition~\ref{prop:cuts}. Otherwise (ii) holds. Given $\delta>0$,
take $x_W$ for $W=U_\delta$ and any $(x_\lambda)\in\cA_t$. Eventually
$x_W\le x_\lambda<x_W+\varepsilon$, and passing to the limit gives
$x_W\le t\le x_W+\varepsilon$. By \eqref{eq:tail},
$s\le x_W\le t\le x_W+\varepsilon<s+\delta+\varepsilon$. Since $\delta$
is arbitrary, $s\le t\le s+\varepsilon$, i.e.\
$\dS(s,t)\le\varepsilon$.

For $0<\varepsilon<1/2$ we have
$\{\dS\le\varepsilon\}\subseteq\{\dS<2\varepsilon\}$, so the two
inclusions show that the images under $\iota\times\iota$ of the sets
$\{\dS<\varepsilon\}$ and the sets $\widehat{U_\varepsilon}$ generate
the same filter on $\widehat D\times\widehat D$.
\end{proof}

\begin{corollary}\label{cor:dense}
The $\Lambda$-completion of $(D,\dS)$ is $(\R,\dS)$, via an isomorphism
extending the inclusion $D\hookrightarrow\R$, if and only if $D$ is
dense in $\R$. In particular, the $\Lambda$-completion of $(\Q,\dS)$ is
$(\R,\dS)$. By Remark~\ref{rem:meet}, the meet of its two topologies is
the usual topology of $\R$.
\end{corollary}

\begin{proof}
If $D$ is dense, every $s\in\R$ is approached by points of $D$ from
both sides, so $\Dst=\R$. If $D$ is not dense, choose an open interval
$I$ disjoint from $D$. Then $I\cap\Dst=\emptyset$. Moreover, an
isomorphism of $(\Dst,\dS)$ onto $(\R,\dS)$ extending the inclusion
fixes every $s\in\Dst$, since $s$ is a $\tau(\dS)$-limit of a net in
$D$; so it is the inclusion, which is not onto.
\end{proof}

\begin{proposition}\label{prop:lcomplete}
$(D,\dS)$ is $\Lambda$-complete if and only if $D=\Dst$. In particular,
$(\R,\dS)$ is $\Lambda$-complete and $(\Q,\dS)$ is not.
\end{proposition}

\begin{proof}
Suppose $D=\Dst$. Every $\Lambda$-cut is then $\xi_s=\varphi(s)$ with
$s\in D$. Its first-class nets $\tau(\dS)$-converge to $s$ and its
second-class nets $\tau(\dS^{-1})$-converge to $s$, so both conditions
of $\Lambda$-completeness hold. Suppose instead that $s\in\Dst\setminus
D$, and let $(x_a)\in\cA_s$. If $(x_a)$ $\tau(\dS)$-converged to some
$q\in D$, it would converge to $q$ in the usual topology, forcing
$q=s\notin D$. Hence $(x_a)$ does not converge.
\end{proof}

\begin{proposition}\label{prop:bicomplete}
Every $(D,\dS)$ is bicomplete. Hence its bicompletion is $(D,\dS)$
itself. In particular, the bicompletion of $(\Q,\dS)$ is $\Q$, while
its $\Lambda$-completion is $\R$.
\end{proposition}

\begin{proof}
For $x\neq y$, one of $\dS(x,y)$, $\dS(y,x)$ equals $1$, so
$\dS^{\ast}=\max(\dS,\dS^{-1})$ is the discrete $\{0,1\}$-metric.
Every Cauchy net for it is eventually constant.
\end{proof}

\begin{remark}
No ideal points $\pm\infty$ appear (Remark~\ref{rem:increasing}).
Compare this with the order quasi-uniformity $\mathcal{O}$ on $\Q$,
generated by $E_{ab}=\{(y,z): y<a\Rightarrow z<b\}$ for $a<b$. That
quasi-uniformity is totally bounded, and its bicompletion is the
Dedekind--MacNeille completion with $\pm\infty$ adjoined.
\end{remark}

% ---------------------------------------------------------------------
\section{Cut points, linear specialization, and the real line}\label{sec:cut}
% ---------------------------------------------------------------------

\begin{lemma}\label{lem:cut}
Let $(X,\tau)$ be a space and $\U$ a quasi-uniformity on $X$ with
$\tau(\U^{\ast})=\tau$. Suppose the specialization relation
$x\le y\iff(x,y)\in\bigcap\U$ is a linear order. Then for every
$p\in X$ the sets $\{a:a<p\}$ and $\{a:a>p\}$ are $\tau$-open. Hence
every point that is not an end point of $(X,\le)$ is a cut point of
$X$.
\end{lemma}

\begin{proof}
Let $a<p$. Then $p\not\le a$, so $(p,a)\notin U$ for some $U\in\U$.
Choose $V\in\U$ with $V\circ V\subseteq U$. Suppose some $z$ satisfies
$(z,a)\in V$ and $p\le z$. Then $(p,z)\in\bigcap\U\subseteq V$, so
$(p,a)\in V\circ V\subseteq U$, which is a contradiction. Thus the
$\tau(\U^{-1})$-neighbourhood $V^{-1}[a]$ misses $\{z:z\ge p\}$, i.e.\
$V^{-1}[a]\subseteq\{z:z<p\}$ by linearity. Hence $\{a<p\}$ is
$\tau(\U^{-1})$-open, and so $\tau$-open. The set $\{a>p\}$ is handled
dually with $V[a]$.
\end{proof}

\begin{corollary}
If a connected space with more than two points admits a
quasi-uniformity as in Lemma~\ref{lem:cut}, then all of its points,
except at most two, are cut points. In particular, $S^1$
and $\R^2$ admit no quasi-uniformity $\U$ with $\tau(\U^\ast)$ equal
to their topology and $\bigcap\U$ linear.
\end{corollary}

\begin{example}\label{ex:RK}
This is the $K$-topology of \cite[\S13]{Mu}. Recall that a point $p$
of a connected space $X$ is a \emph{strong cut
point} if $X\setminus\{p\}$ has exactly two components. Let
$K=\{1/n:n\ge1\}$ and let $\R_K$ be $\R$ with the topology generated by
the usual open sets and the sets $G\setminus K$, $G$ usual open. The
space $\R_K$ is Hausdorff and separable ($\Q$ is dense), and it is not
regular, since $0$ and the closed set $K$ cannot be separated.

Every interval $I$ of $\R_K$ is connected. Indeed, on $\R\setminus\{0\}$
and on $(-\infty,0]$ the topology of $\R_K$ coincides with the usual
one, because $K$ is closed and discrete in $\R\setminus\{0\}$ and does
not meet $(-\infty,0]$. Suppose $I=A\sqcup B$ with $A,B$ relatively
open and $0\in A$. The connected sets $I\cap(-\infty,0]$ and
$I\cap(0,\infty)$ each lie in $A$ or in $B$; the first lies in $A$. If
$I\cap(0,\infty)\subseteq B$ were non-empty, then $A$ would contain a set
$((-\varepsilon,\varepsilon)\setminus K)\cap I$, which meets
$I\cap(0,\infty)$, a contradiction. Hence $B=\emptyset$. Intervals
avoiding $0$ are connected for the usual topology.

Consequently $\R_K$ is connected, and for each $p$ the open sets
$(-\infty,p)$ and $(p,\infty)$ are connected and partition
$\R_K\setminus\{p\}$, so $p$ is a strong cut point. Hence
$\R_K\not\cong\R$: the properties $T_1$, separable, connected and strong
cut-point do not characterize $\R$. A locally connected counterexample
is given in \cite{FK}.
\end{example}

% ---------------------------------------------------------------------
\section{A characterization of the real line}\label{sec:char}
% ---------------------------------------------------------------------

Lemma~\ref{lem:cut} suggests that the order should be part of the
quasi-uniform structure from the start, rather than produced by a
maximality argument. Throughout, $\le$ is a linear order on $X$ and
$G(\le)=\{(x,y):x\le y\}$.

\begin{definition}\label{def:oriented}
A quasi-uniformity $\U$ on $X$ is \emph{$\le$-oriented} if it has a
base $\mathfrak{B}$ whose members $B$ satisfy:
\begin{enumerate}
\item[(a)] $B\subseteq G(\le)$;
\item[(b)] $B$ is \emph{convex}: if $(x,z)\in B$ and $x\le y\le z$,
then $(x,y)\in B$ and $(y,z)\in B$.
\end{enumerate}
A $\le$-oriented $\U$ is \emph{chainable} if for all $a\le b$ in $X$
and every $U\in\U$ there are $a=z_0,z_1,\dots,z_n=b$ with
$(z_{k-1},z_k)\in U$ for $k=1,\dots,n$.
\end{definition}

This notion is introduced here. Its prototype is the quasi-uniformity
of the Sorgenfrey quasi-metric $\dS$ on $\R$
(Example~\ref{ex:sorg-oriented}).

Throughout the paper we use the following labels for a quasi-uniformity
$\U$ on a linearly ordered set $(X,\le)$:
\begin{enumerate}
\item[(O)] $\U$ is $\le$-oriented;
\item[(T)] $\bigcap\U=\Delta$, where $\bigcap\U$ is the intersection of
all entourages; equivalently, $\tau(\U)$ is a $T_1$ topology;
\item[(C)] $\U$ is chainable;
\item[($\Lambda$)] $(X,\U)$ is $\Lambda$-complete.
\end{enumerate}
Under (O), $\bigcap\U\subseteq G(\le)$, so (T) says that no pair $a<b$
lies in every entourage; by Remark~\ref{rem:oriented} below, it is
equivalent to: for all $a<b$ there is $B\in\mathfrak{B}$ with
$B[a]\subseteq[a,b)$. This differs from the setting of Nachbin's
ordered spaces \cite{Na}, where the order is recovered as $\bigcap\U$;
here the graph $G(\le)$ is itself an entourage, and $\bigcap\U=\Delta$
by (T).

\begin{example}\label{ex:sorg-oriented}
For every $D\subseteq\R$, the quasi-uniformity of $\dS$ is
$\le$-oriented, with base $\{U_\varepsilon\}$. It is chainable if and
only if for all $a<b$ in $D$ and every $\varepsilon>0$ there is a
finite chain from $a$ to $b$ in $D$ with steps shorter than
$\varepsilon$. For example, $\Q$ and $\R$ are chainable,
while $(0,1)\cup(2,3)$ is not.
\end{example}

\begin{remark}\label{rem:oriented}
Let $\U$ be $\le$-oriented and $B\in\mathfrak{B}$. By (a) and (b),
$B[x]$ is an order-convex set with least element $x$, and $B^{-1}[x]$
is an order-convex set with greatest element $x$. If $(x,b)\notin B$
for some $b>x$, then $B[x]\subseteq[x,b)$.
\end{remark}

\subsection{Gaps and their \texorpdfstring{$\Lambda$}{Λ}-cuts}
A \emph{gap} of $(X,\le)$ is a partition $X=L\sqcup R$ with $L<R$,
$L\neq\emptyset\neq R$, $L$ without a largest and $R$ without a
smallest element. Thus $(X,\le)$ is Dedekind complete if and only if it
has no gaps. A gap is \emph{$\U$-close} if for every $U\in\U$ there are
$l\in L$ and $r\in R$ with $(l,r)\in U$.

For a gap $g=(L,R)$, let $\cA_g$ be the family of nets $(x_a)$ in $X$
such that $x_a\in R$ eventually and, for every $U\in\U$, there is
$l\in L$ with $(l,x_a)\in U$ eventually. Dually, let $\cB_g$ be the
family of nets $(y_\beta)$ such that $y_\beta\in L$ eventually and, for
every $U\in\U$, there is $r\in R$ with $(y_\beta,r)\in U$ eventually.
Order $\Gamma=L\times R$ by $(l,r)\preceq(l',r')$ if $l\le l'$ and
$r'\le r$. Then $\Gamma$ is directed, and we define the
\emph{canonical nets} $x^0_{(l,r)}=r$ and $y^0_{(l,r)}=l$.

\begin{lemma}\label{lem:gapcut}
Let $\U$ be $\le$-oriented and let $g=(L,R)$ be a $\U$-close gap. Then
$x^0\in\cA_g$ and $y^0\in\cB_g$, and $\xi_g=(\cA_g,\cB_g)$ is a
$\Lambda$-cut of $(X,\U)$.
\end{lemma}

\begin{proof}
\emph{Canonical nets.} Let $U\in\U$, choose $B\in\mathfrak{B}$ with
$B\subseteq U$, and choose $(l_B,r_B)\in B$ with $l_B\in L$ and
$r_B\in R$. If $(l,r)\succeq(l_B,r_B)$, then $l_B<r\le r_B$. By
convexity $(l_B,r)\in B\subseteq U$. Hence $x^0\in\cA_g$, and dually
$y^0\in\cB_g$.

\emph{(1a).} Let $U\in\U$ and choose $V\in\mathfrak{B}$ with
$V\circ V\subseteq U$. For each $(x_a)\in\cA_g$ fix $l_x\in L$ and an
extreme index $\lambda_U(x)$ such that $x_a\in R$ and $(l_x,x_a)\in V$
for $a\ge\lambda_U(x)$. For each $(y_\beta)\in\cB_g$ fix $r_y\in R$ and
$\mu_U(y)$ such that $y_\beta\in L$ and $(y_\beta,r_y)\in V$ for
$\beta\ge\mu_U(y)$. Let $a\ge\lambda_U(x)$ and $\beta\ge\mu_U(y)$, so
that $y_\beta<x_a$.
\begin{itemize}
\item If $l_x\le y_\beta$, then $l_x\le y_\beta\le x_a$, and convexity
of $(l_x,x_a)\in V$ gives $(y_\beta,x_a)\in V\subseteq U$.
\item If $y_\beta<l_x$, then $y_\beta<l_x<r_y$, and convexity gives
$(y_\beta,l_x)\in V$. Hence $(y_\beta,x_a)\in V\circ V\subseteq U$.
\end{itemize}

\emph{(1b).} Let $a\ge\lambda_U(x)$ and $W\in\U$. Let
$(l_0,r_0)=\lambda_W(x^0)$ be the extreme index of the canonical net
for $W$. Since $R$ has no least element, there is $r\in R$ with
$r<\min(x_a,r_0)$. Then $(l_0,r)\succeq(l_0,r_0)$, so
$r\in\cA^{\xi_g}_W$. Moreover $l_x<r<x_a$ and $(l_x,x_a)\in V$, so
convexity gives $(r,x_a)\in V\subseteq U$. The dual half is analogous,
using $y^0$.

\emph{(2).} The proof of (1a) shows that every member of $\cB_g$ is a
conet of every member of $\cA_g$. Conversely, let $(x_a)$ be a net
having every member of $\cB_g$ as a conet, in particular $y^0$. Let
$U\in\U$, choose $B\in\mathfrak{B}$ with $B\subseteq U$, and let
$\gamma_B=(l_B,r_B)$ and $a_B$ be such that $(l,x_a)\in B$ for
$(l,r)\succeq\gamma_B$ and $a\ge a_B$. Then $(l_B,x_a)\in U$ for
$a\ge a_B$, which is the second requirement for $\cA_g$. Moreover
$l\le x_a$ for every $l\in L$ with $l\ge l_B$, so $x_a$ is an upper
bound of $L$. Since $L$ has no largest element, $x_a\in R$. Thus
$(x_a)\in\cA_g$. The maximality of $\cB_g$ is proved dually.
\end{proof}

\begin{remark}
In \cite{AG25} the extreme indices are normalized, without loss of
generality, to be monotone in $U$. The proof above does not use this
normalization.
\end{remark}

\subsection{The theorem}

\begin{theorem}\label{thm:char}
For a non-empty topological space $(X,\tau)$ the following are
equivalent.
\begin{enumerate}
\item[(i)] $(X,\tau)$ is homeomorphic to $\R$.
\item[(ii)] There are a linear order $\le$ on $X$ without end points
and a quasi-uniformity $\U$ on $X$ such that:
 \begin{enumerate}
 \item[(O)] $\U$ is $\le$-oriented;
 \item[(T)] $\bigcap\U=\Delta$, i.e.\ $\tau(\U)$ is $T_1$
(see the paragraph after Definition~\ref{def:oriented});
 \item[(C)] $\U$ is chainable;
 \item[($\Lambda$)] $(X,\U)$ is $\Lambda$-complete;
 \item[(S)] $\tau=\tau(\U)\wedge\tau(\U^{-1})$, and $\tau$ is
 separable.
 \end{enumerate}
\end{enumerate}
Moreover, in (ii) the topologies $\tau(\U)$ and $\tau(\U^{-1})$ are the
right and the left Sorgenfrey topologies of $\le$, and the order $\le$
is determined by $\U$ (Remark~\ref{rem:uniqueorder}).
\end{theorem}

\begin{proof}
(i)$\Rightarrow$(ii). It suffices to treat $X=\R$ with its usual order
and $\U=\U_{\dS}$. (O) holds with the base $\{U_\varepsilon\}$. (T)
holds because $\dS(x,y)=0$ only for $x=y$. (C) holds because one can
use steps of length $<\varepsilon$. ($\Lambda$) is
Proposition~\ref{prop:lcomplete} with $D=\R$. (S) is
Remark~\ref{rem:meet}, together with the density of $\Q$.

(ii)$\Rightarrow$(i). Let $\mathfrak{B}$ be a base as in (O).

\emph{Step 1: $\tau(\U)$ is the right Sorgenfrey topology of $\le$,
generated by the intervals $[x,b)$.} Let $x\in X$ and $B\in\mathfrak{B}$.
Pick $b'>x$ (no end points) and apply (C) to $x\le b'$ and $B$. Let
$z_k$ be the first term of the chain with $z_k\neq x$; then $z_{k-1}=x$
and $z_k>x$. Since $(x,z_k)\in B$, convexity gives
$[x,z_k]\subseteq B[x]$. Conversely, for $b>x$, (T) gives some
$B\in\mathfrak{B}$ with $(x,b)\notin B$, and then $B[x]\subseteq[x,b)$
by Remark~\ref{rem:oriented}. Hence $\{B[x]\}$ and $\{[x,b):b>x\}$ are
equivalent neighbourhood bases at $x$. The argument for
$\tau(\U^{-1})$ and the intervals $(a,x]$ is dual: apply (C) to
$a'\le x$ with $a'<x$, and use the last step of the chain.

\emph{Step 2: $\tau$ is the order topology $\tau_\le$.} Every open
interval satisfies $(a,b)=\bigcup_{x\in(a,b)}[x,b)=\bigcup_{x\in(a,b)}(a,x]$,
and similarly for open rays. Hence
$\tau_\le\subseteq\tau(\U)\wedge\tau(\U^{-1})$. Conversely, let $G$ be
open in both topologies and $x\in G$. Then $[x,b)\subseteq G$ and
$(a,x]\subseteq G$ for some $a<x<b$, so $(a,b)\subseteq G$. By (S),
$\tau=\tau_\le$.

\emph{Step 3: $\le$ is dense.} Suppose $a<b$ and no element lies
strictly between them. For each $U\in\U$, a chain from $a$ to $b$ as in
(C) can be taken inside $\mathfrak{B}$-members contained in $U$, so its
terms lie in $[a,b]=\{a,b\}$. Some step is therefore $(a,b)$. Thus
$(a,b)\in\bigcap\U$, contradicting (T).

\emph{Step 4: $\le$ is Dedekind complete.} Let $g=(L,R)$ be a gap. Fix
$U\in\U$ and pick $l\in L$, $r\in R$. A chain from $l$ to $r$ with
steps in $U$ must contain a step $(z_{k-1},z_k)$ with $z_{k-1}\in L$
and $z_k\in R$. Hence $g$ is $\U$-close, and by
Lemma~\ref{lem:gapcut}, $\xi_g$ is a $\Lambda$-cut with $x^0\in\cA_g$
and $y^0\in\cB_g$. By ($\Lambda$) (Definition~3.7(2) of \cite{AG25}),
there is $p\in X$ such that $x^0$ $\tau(\U)$-converges to $p$ and $y^0$
$\tau(\U^{-1})$-converges to $p$.

From the first convergence, for each $B\in\mathfrak{B}$ there is
$(l_B,r_B)$ with $(p,r)\in B\subseteq G(\le)$ for all $r\le r_B$ in
$R$. Thus $p$ is a lower bound of $R$. Since $R$ has no least element,
$p\in L$. From the second convergence, $(l,p)\in B$ for all $l\ge l'_B$
in $L$. Thus $p$ is an upper bound of $L$, and so $p\in R$. This is a
contradiction, so there are no gaps.

\emph{Step 5.} Let $D$ be a countable $\tau$-dense set. Since $\le$ is
dense without end points, every interval $(a,b)$ with $a<b$ is
non-empty and open, so $D$ is order-dense in $X$. Thus $(X,\le)$ is a
Dedekind complete dense linear order without end points that has a
countable order-dense subset. By Cantor's classical theorem \cite{Ca} it is
order-isomorphic to $(\R,\le)$. An order isomorphism is a homeomorphism
of the order topologies, and $\tau=\tau_\le$ by Step 2.
\end{proof}

\begin{remark}[Comparison with the cut-point conditions]
The hypotheses of Theorem~\ref{thm:char} correspond to the conditions
$T_1$, separable, connected and strong cut-point as follows:
\begin{itemize}
\item $T_1$ corresponds to (T). In fact, in the presence of (O), (T) is
equivalent to the $T_0$ property of $\tau(\U)\wedge\tau(\U^{-1})$: if
$a<b$ and $(a,b)\in\bigcap\U$, then every set that is open in both
$\tau(\U)$ and $\tau(\U^{-1})$ contains $a$ if and only if it
contains~$b$. Conversely, assume (T) and let $x<b$. Some
$B\in\mathfrak{B}$ satisfies $(x,b)\notin B$, so $B[x]\subseteq[x,b)$
by Remark~\ref{rem:oriented}, while $B^{-1}[x]\subseteq(\leftarrow,x]$
always. Hence $(\leftarrow,b)$ is open in both topologies, and dually
so is $(a,\rightarrow)$; thus the meet is even $T_1$. This uses only
(O) and (T).
\item Separability corresponds to (S).
\item The cut-point property is encoded by the order: by Step~2, each
$X\setminus\{p\}$ splits into the open sets $(\leftarrow,p)$ and
$(p,\rightarrow)$ (compare Lemma~\ref{lem:cut}). That these two sets
are connected, i.e.\ that $p$ is a \emph{strong} cut point, follows
from (C) and ($\Lambda$): by Steps~3--4 the order is dense and
Dedekind complete, and the intervals of such an order are connected in
its order topology. It fails without (C) or without ($\Lambda$), as the
spaces in Remark~\ref{rem:indep}(2) and (1) show.
\item Connectedness is split into the uniform condition (C) and the
completeness condition ($\Lambda$).
\end{itemize}
In \cite{TZ}, an order topology is the \emph{supremum} of two minimal
$T_0$ topologies. Here the order topology appears as the \emph{meet}
of two Sorgenfrey topologies, which are $T_2$ and are induced by
mutually conjugate quasi-uniformities.
\end{remark}

\begin{remark}[Uniqueness of the order]\label{rem:uniqueorder}
In (ii) the order is determined by $\U$: it is the only linear order
whose graph belongs to $\U$. Indeed, let $\le'$ be a linear order with
$G(\le')\in\U$, and let $a\le b$. A chain from $a$ to $b$ as in (C) with
steps in $G(\le')$ gives $a\le' b$. Hence $\le\,\subseteq\,\le'$, and
the two linear orders coincide.
\end{remark}

\begin{remark}[The hypotheses cannot be omitted]\label{rem:indep}
\begin{enumerate}
\item ($\Lambda$) cannot be replaced by bicompleteness. The space
$(\Q,\le,\U_{\dS})$ satisfies (O), (T), (C) and (S) with $\tau$ the
usual topology of $\Q$, and it is bicomplete
(Proposition~\ref{prop:bicomplete}), but $\Q\not\cong\R$. It fails
($\Lambda$) (Proposition~\ref{prop:lcomplete}), and its
$\Lambda$-completion is $(\R,\dS)$ (Corollary~\ref{cor:dense}).
\item (C) cannot be omitted. Take $X=(0,1)\cup(2,3)\subseteq\R$ with
$\dS$. It satisfies (O), (T), ($\Lambda$) (Proposition~\ref{prop:lcomplete},
since $\Dst=X$) and (S), but it is disconnected. The gap between
$(0,1)$ and $(2,3)$ is not $\U$-close.
\item (T) cannot be omitted. Take $X=\mathbb{Z}$ with its usual order
and the quasi-uniformity $\U$ consisting of all supersets of $G(\le)$.
Then (O) and (C) hold trivially, and $\tau(\U)\wedge\tau(\U^{-1})$ is
the indiscrete topology, which is separable; but (T) fails. To see
($\Lambda$), let $\xi=(\cA,\cB)$ be a $\Lambda$-cut. By (1a) for the
entourage $G(\le)$, every $y\in\cB^\xi_{G(\le)}$ is below every
$x\in\cA^\xi_{G(\le)}$. Thus $\cB^\xi_{G(\le)}$ is a non-empty subset
of $\mathbb{Z}$ that is bounded above, and it has a largest element
$p$. Then $y\le p\le x$ for all such $x$ and $y$, so every member of
$\cA$ is eventually in $[p,\rightarrow)=G(\le)[p]$ and every member of
$\cB$ is eventually in $(\leftarrow,p]$. Since every entourage contains
$G(\le)$, the members of $\cA$ $\tau(\U)$-converge to $p$ and the
members of $\cB$ $\tau(\U^{-1})$-converge to $p$. Moreover, $p$ is the only such point: by maximality the constant net
at $p$ belongs to both classes, and if it $\tau(\U)$-converges and
$\tau(\U^{-1})$-converges to $q$, then $q\le p\le q$. The indiscrete space
$\mathbb{Z}$ is not homeomorphic to $\R$.
\item Separability cannot be omitted, see Corollary~\ref{cor:suslin}.
\item The assumption that $\le$ has no end points can be dropped at
the cost of further cases; we only sketch the changes. Steps~1--5 remain valid with $[x,b)$
replaced by $\{x\}$ at a largest element and $(a,x]$ by $\{x\}$ at a
least element, and with Cantor's theorem replaced by its versions for
orders with end points. Accordingly, $X$ is homeomorphic to $\R$, $[0,1)$,
$[0,1]$ or a single point, according as $\le$ has no end point,
exactly one end point, two distinct end points, or $X$ is a singleton.
\end{enumerate}
\end{remark}

% ---------------------------------------------------------------------
\section{The bitopological picture: Thron--Zimmerman, Pervin and Skula}
\label{sec:skula}
% ---------------------------------------------------------------------

Recall the following facts about a topology $\sigma$ on $X$. The
\emph{Pervin quasi-uniformity} $\mathcal{P}(\sigma)$ has subbase
$S_G=(G\times G)\cup((X\setminus G)\times X)$, $G\in\sigma$. It
satisfies $\tau(\mathcal{P}(\sigma))=\sigma$, and $\tau(\mathcal{P}(\sigma)^{-1})$
is the topology $\sigma^{c}$ that has the $\sigma$-closed sets as a
base. The supremum
\[
\operatorname{Sk}(\sigma)=\sigma\vee\sigma^{c}=\tau(\mathcal{P}(\sigma)^{\ast})
\]
is the \emph{Skula topology} (or $b$-topology) of $\sigma$; see
\cite{Sk,FL,K}. If $\sigma$ is $T_1$, then $\operatorname{Sk}(\sigma)$ is
discrete.

For a linear order $\le$ on $X$, let $\tau_L$ be the \emph{lower
topology}, generated by the rays $(\leftarrow,b)$, and let $\tau_U$ be
the \emph{upper topology}, generated by the rays $(a,\rightarrow)$.
Thus $\tau_\le=\tau_L\vee\tau_U$. When $\le$ has no end points,
$\tau_L$ and $\tau_U$ are nested, and the complements of point closures
($\cl_{\tau_L}\{x\}=[x,\rightarrow)$) form a base. So $\tau_L$ and
$\tau_U$ are the two minimal $T_0$ topologies of the Thron--Zimmerman
theorem \cite{L69,TZ}. Write $S_r$ and $S_l$ for the right and the left
Sorgenfrey topologies of $\le$, generated by the intervals $[a,b)$ and
$(a,b]$ respectively.

\begin{lemma}\label{lem:skula}
Let $\le$ be a linear order without end points. Then
\[
\operatorname{Sk}(\tau_L)=S_r,\qquad \operatorname{Sk}(\tau_U)=S_l,
\qquad
\operatorname{Sk}(\tau_L)\wedge\operatorname{Sk}(\tau_U)=\tau_L\vee\tau_U=\tau_\le .
\]
\end{lemma}

\begin{proof}
The open sets of $\tau_L$ are lower sets, so its closed sets are upper
sets, and $[x,\rightarrow)$ is $\tau_L$-closed. Hence
$[x,b)=(\leftarrow,b)\cap[x,\rightarrow)\in\operatorname{Sk}(\tau_L)$.
Conversely, let $O$ be $\tau_L$-open, let $F$ be $\tau_L$-closed, and
let $x\in O\cap F$. Then $(\leftarrow,b)\subseteq O$ for some $b>x$,
and $[x,\rightarrow)\subseteq F$, so $[x,b)\subseteq O\cap F$. Thus the
basic sets of $\operatorname{Sk}(\tau_L)$ are $S_r$-open. The case of
$\tau_U$ is dual. The last equality is Step~2 of the proof of
Theorem~\ref{thm:char}.
\end{proof}

Thus the order topology is at the same time the \emph{supremum} of the
two minimal $T_0$ topologies (Thron--Zimmerman) and the \emph{meet} of
their Skula topologies.

\subsection{Flattening an oriented quasi-uniformity}
Let $\U$ be $\le$-oriented with base $\mathfrak{B}$ as in
Definition~\ref{def:oriented}, and write $G(\ge)=G(\le)^{-1}$. Let
$\U^\flat$ be the filter generated by $\{B\cup G(\ge):B\in\mathfrak{B}\}$.

\begin{theorem}\label{thm:flat}
Let $\le$ be a linear order without end points, and let $\U$ be a
$\le$-oriented quasi-uniformity satisfying (T) and (C). Then:
\begin{enumerate}
\item $\U^\flat$ is a quasi-uniformity and $\U=\U^\flat\vee\langle G(\le)\rangle$,
where $\langle G(\le)\rangle$ is the filter generated by $G(\le)$;
\item $\bigcap\U^\flat=G(\ge)$ is a linear order: the specialization
order of $\U^\flat$ is the reverse of $\le$;
\item $\tau(\U^\flat)=\tau_L$ and $\tau((\U^\flat)^{-1})=\tau_U$, which
are the two minimal $T_0$ topologies of Thron--Zimmerman;
\item $\tau(\U)=\operatorname{Sk}(\tau(\U^\flat))$ and
$\tau(\U^{-1})=\operatorname{Sk}(\tau((\U^\flat)^{-1}))$;
\item $\tau(\U)\wedge\tau(\U^{-1})=\tau(\U^\flat)\vee\tau((\U^\flat)^{-1})=\tau_\le$,
and $\tau(\U^\ast)$ is discrete, i.e.\ it is the Skula topology of the
$T_1$ topology $\tau_\le$.
\end{enumerate}
\end{theorem}

\begin{proof}
(1) Let $B\in\mathfrak{B}$ and choose $V\in\mathfrak{B}$ with
$V\circ V\subseteq B$. Let $(x,y),(y,z)\in V\cup G(\ge)$. We show that
$(x,z)\in B\cup G(\ge)$.
\begin{itemize}
\item If both pairs lie in $V$, then $(x,z)\in B$.
\item If both lie in $G(\ge)$, then $z\le x$.
\item If $(x,y)\in V$ and $z\le y$, then either $z\le x$, or $x<z\le y$
and convexity gives $(x,z)\in V\subseteq B$.
\item If $y\le x$ and $(y,z)\in V$, then either $z\le x$, or
$y\le x<z$ and convexity gives $(x,z)\in V\subseteq B$.
\end{itemize}
Moreover $(B\cup G(\ge))\cap G(\le)=B\cup\Delta=B$, which proves the
second assertion.

(2) $\bigcap_B(B\cup G(\ge))=\bigl(\bigcap\mathfrak{B}\bigr)\cup G(\ge)=\Delta\cup G(\ge)$
by (T).

(3) By Step~1 of the proof of Theorem~\ref{thm:char},
$[x,z_1]\subseteq B[x]\subseteq[x,b)$ for suitable $z_1,b>x$, where
$b>x$ can be prescribed. Hence
$x\in(\leftarrow,z_1)\subseteq(B\cup G(\ge))[x]\subseteq(\leftarrow,b)$.
Since the open sets $(\leftarrow,c)$, $c>x$, form a neighbourhood base
of $\tau_L$ at $x$, the two neighbourhood filters coincide. The conjugate
is dual. Minimality was recalled above.

(4) By Step~1 of the proof of Theorem~\ref{thm:char}, $\tau(\U)=S_r$
and $\tau(\U^{-1})=S_l$. Now apply Lemma~\ref{lem:skula}.

(5) Lemma~\ref{lem:skula}. Moreover, $\tau(\U^\ast)=S_r\vee S_l$ is
discrete, since $[x,b)\cap(a,x]=\{x\}$.
\end{proof}

\begin{example}
For $\U=\U_{\dS}$ on $\R$ we have $U_\varepsilon\cup G(\ge)=\{(x,y):y<x+\varepsilon\}$.
So $\U^\flat$ is the quasi-uniformity of the upper quasi-metric
$d(x,y)=\max(y-x,0)$, whose topologies are the lower and the upper
topology. The Sorgenfrey quasi-metric is obtained from it by adding the
single entourage $G(\le)$.
\end{example}

\begin{remark}[An explicit Thron--Zimmerman pair]\label{rem:oldproof}
To apply the Thron--Zimmerman theorem one needs two quasi-uniformities
$\mathfrak V$ and $\mathfrak W$ with the following properties:
\begin{itemize}
\item their specialization orders are mutually inverse linear orders;
\item they induce minimal $T_0$ topologies;
\item the supremum of these topologies is $\tau$.
\end{itemize}
By Lemma~\ref{lem:cut} and Example~\ref{ex:RK}, such a pair cannot be
obtained from $T_1$ and connectedness alone. Under the hypotheses of
Theorem~\ref{thm:char}, however, such a pair exists, and it is
explicit: $\mathfrak V=\U^\flat$ and $\mathfrak W=(\U^\flat)^{-1}$.
Theorem~\ref{thm:flat} shows that the pair carries less information
than $\U$: the order is the \emph{specialization order} of $\U^\flat$
but an \emph{entourage} of $\U$, and adding this single entourage
passes from the $T_0$ level (Thron--Zimmerman) to the $T_1$ level
(Skula). In
particular, \cite[Thm.~2]{TZ}, which states that a space is
homeomorphic to $\R$ if and only if it is a connected, separable
$T_1$-space whose topology is the supremum of two non-compact minimal
$T_0$ topologies, gives a second proof of (ii)$\Rightarrow$(i) in
Theorem~\ref{thm:char}: by Steps~1--4, $\tau=\tau_\le$ is a connected
$T_1$ topology; by Theorem~\ref{thm:flat} it is the supremum of the
minimal $T_0$ topologies $\tau_L=\tau(\U^\flat)$ and
$\tau_U=\tau((\U^\flat)^{-1})$; and these are non-compact because $\le$
has no end points.
\end{remark}

\begin{remark}[Why the Skula level is the right one for completion]
At the $T_0$ level, the first classes of different $\Lambda$-cuts
overlap. In $(\Q,\U^\flat)$, the net $x_n=-n$ $\tau(\U^\flat)$-converges
to every point, so it lies in the first class of every $\varphi(q)$.
At the Skula level, the first classes are pairwise disjoint
(Proposition~\ref{prop:cuts} and Lemma~\ref{lem:exclusive}). The extra entourage $G(\le)$ is exactly
what makes the $\Lambda$-cuts behave like Dedekind cuts.
\end{remark}

\subsection{The Pervin quasi-uniformity and the cuts at infinity}
On $\Q$, Lemma~\ref{lem:skula} gives $\tau(\mathcal{P}(\tau_L)^\ast)=S_r=\tau(\U_{\dS})$.
Thus the Pervin quasi-uniformity of the lower topology and the
Sorgenfrey quasi-metric lead to the same Skula topology, the first
through its symmetrization and the second directly. Their
$\Lambda$-completions, however, are different.

\begin{proposition}\label{prop:pervin}
On $\Q$ with $\le$ the usual order, let $\mathcal{P}=\mathcal{P}(\tau_L)$.
Let $\cA_{+\infty}$ be the family of all nets, and $\cB_{+\infty}$ the
family of nets tending to $+\infty$. Then
$\xi_{+\infty}=(\cA_{+\infty},\cB_{+\infty})$ is a $\Lambda$-cut of
$(\Q,\mathcal{P})$, different from every $\varphi(q)$. Similarly, if
$\cA_{-\infty}$ is the family of nets tending to $-\infty$ and
$\cB_{-\infty}$ the family of all nets, then
$\xi_{-\infty}=(\cA_{-\infty},\cB_{-\infty})$ is a $\Lambda$-cut,
different from every $\varphi(q)$ and from $\xi_{+\infty}$. In contrast, $(\Q,\dS)$ has no
$\Lambda$-cut at $\pm\infty$ (Remark~\ref{rem:increasing}).
\end{proposition}

\begin{proof}
The open sets of $\tau_L$ are $(\leftarrow,c)\cap\Q$, $c\in\R\cup\{\pm\infty\}$.
For a finite $C\subseteq\R$ the basic entourage is
$S_C=\{(x,y): \forall c\in C\ (x<c\Rightarrow y<c)\}$.

For $W\in\mathcal{P}$ fix a finite set $C_W$ with $S_{C_W}\subseteq W$;
enlarging $C_W$ only shrinks $S_{C_W}$, so we may assume
$C_W\neq\emptyset$. For $(y_\mu)\in\cB_{+\infty}$ choose $\mu_W$ with
$y_\mu>\max C_W$ for $\mu\ge\mu_W$. Choose the indices
$\lambda_W$ arbitrarily. Then (1a) holds, because the premise $y_\mu<c$
never occurs.

In (1b), for $x_\lambda$ take $x'=x_\lambda$, a term of the constant
net $(x_\lambda)\in\cA_{+\infty}$. For $y_\mu$ the required relation
$(y_\mu,y')\in S_{C_U}$ holds for every $y'$, because $y_\mu>\max C_U$;
take any $y'\in\cB^\xi_W$, which is non-empty.

For (2), every net has every member of $\cB_{+\infty}$ as a conet, by
the same argument. Conversely, suppose $(y_\beta)$ is a conet of every
constant net $q\in\Q$. Taking $C=\{q\}$, we get $y_\beta\ge q$
eventually. Hence $y_\beta\to+\infty$.

Finally, the constant net $q+1$ belongs to $\cA_{+\infty}$ but does not
$\tau_L$-converge to $q$, so $\xi_{+\infty}\neq\varphi(q)$.

For $\xi_{-\infty}$, choose $\lambda_W$ with $x_\lambda<\min C_W$ for
$\lambda\ge\lambda_W$ and the indices $\mu_W$ arbitrarily. Then (1a)
holds, because the conclusion $x_\lambda<c$ is always true. In (1b),
any $x'\in\cA^\xi_W$ works for $x_\lambda$, since $x_\lambda<c$ for all
$c\in C_U$ gives $(x',x_\lambda)\in S_{C_U}$; for $y_\mu$ take
$y'=y_\mu$, a term of the constant net $(y_\mu)\in\cB_{-\infty}$. For
(2), every net is a conet of every member of $\cA_{-\infty}$, by (1a).
Conversely, if $(x_a)$ has every constant net as a conet, then for
$c\in\Q$ and $q<c$ the condition $(q,x_a)\in S_{\{c\}}$ eventually
gives $x_a<c$ eventually, so $x_a\to-\infty$. The constant net $q-1$
lies in $\cB_{-\infty}$ but does not $\tau(\mathcal{P}^{-1})$-converge
to $q$, since $[q,\rightarrow)\cap\Q$ is a
$\tau(\mathcal{P}^{-1})$-neighbourhood of $q$, so
$\xi_{-\infty}\neq\varphi(q)$; and $\cA_{-\infty}\neq\cA_{+\infty}$.
\end{proof}

\begin{corollary}\label{cor:pervin-indiscrete}
The meet $\tau(\widehat{\mathcal P})\wedge\tau(\widehat{\mathcal P}^{-1})$
of the two topologies of the $\Lambda$-completion of
$(\Q,\mathcal{P}(\tau_L))$ is indiscrete.
\end{corollary}

\begin{proof}
Since $\cA_{+\infty}$ contains all nets, $\cA_\eta\subseteq\cA_{+\infty}$
for every $\Lambda$-cut $\eta$, so clause (i) in the definition of
$\widehat U$ gives $(\xi_{+\infty},\eta)\in\widehat U$ for every $U$
and every $\eta$. Hence the only $\tau(\widehat{\mathcal P})$-open set
containing $\xi_{+\infty}$ is the whole space, and $\xi_{+\infty}$
belongs to every non-empty $\tau(\widehat{\mathcal P}^{-1})$-open set.
A non-empty set open in both topologies therefore contains
$\xi_{+\infty}$, and hence is the whole space.
\end{proof}

All $\Lambda$-cuts of $(\Q,\mathcal{P})$ can be determined. For nets
$x=(x_a)$ and $y=(y_\beta)$ in $\Q$ put
\[
E(x)=\{c\in\R: x_a<c\text{ eventually}\},\qquad
F(y)=\{c\in\R: y_\beta\ge c\text{ eventually}\}.
\]
Then $E(x)$ is an upper set and $F(y)$ a lower set of $\R$. For an
upper set $H$ of $\R$ put
\[
\cA_H=\{x: H\subseteq E(x)\},\qquad
\cB_H=\{y:\R\setminus H\subseteq F(y)\},\qquad
\xi_H=(\cA_H,\cB_H).
\]
The upper sets of $\R$ are $\emptyset$, $\R$, $[s,\rightarrow)$ and
$(s,\rightarrow)$, $s\in\R$; we write $\xi_s^-=\xi_{[s,\rightarrow)}$
and $\xi_s^+=\xi_{(s,\rightarrow)}$.

\begin{theorem}[The $\Lambda$-cuts of the Pervin structure]\label{thm:pervin-cuts}
The $\Lambda$-cuts of $(\Q,\mathcal{P}(\tau_L))$ are exactly the pairs
$\xi_H$, $H$ an upper set of $\R$, and they are pairwise distinct.
Thus they are $\xi_\emptyset=\xi_{+\infty}$, $\xi_\R=\xi_{-\infty}$
and $\xi_s^-,\xi_s^+$ for $s\in\R$, and $\varphi(q)=\xi_q^+$ for
$q\in\Q$. Ordered by inclusion of first classes, they form the linear
order $\{-\infty\}\cup(\R\times\{-,+\})\cup\{+\infty\}$, with
$\R\times\{-,+\}$ ordered lexicographically: a split real line with
two end points.
\end{theorem}

\begin{proof}
\emph{Conets.} We claim that $y$ is a conet of $x$ if and only if
$E(x)\cup F(y)=\R$. The basic entourages are $S_C$, $C\subseteq\R$
finite, and $(y_\beta,x_a)\in S_C$ means that $y_\beta\ge c$ or
$x_a<c$ for each $c\in C$; so it suffices to treat $C=\{c\}$. If
$c\notin F(y)$, then for every $\beta_0$ there is $\beta\ge\beta_0$
with $y_\beta<c$, and the conet condition forces $x_a<c$ for all large
$a$, i.e.\ $c\in E(x)$. The converse is clear.

\emph{Canonical sequences.} For each upper set $H$ there is a sequence
$c^H$ in $\Q$ with $E(c^H)=H$ and $F(c^H)=\R\setminus H$: a sequence
tending to $+\infty$ for $H=\emptyset$, to $-\infty$ for $H=\R$, a
strictly increasing sequence converging to $s$ for $H=[s,\rightarrow)$,
and a strictly decreasing one converging to $s$ for
$H=(s,\rightarrow)$. In particular $c^H\in\cA_H\cap\cB_H$.

\emph{Every $\Lambda$-cut is some $\xi_H$.} Let $\xi=(\cA,\cB)$ be a
$\Lambda$-cut and $H=\R\setminus\bigcap_{y\in\cB}F(y)$, an upper set.
By maximality and the description of conets,
$\cA=\{x: E(x)\supseteq\R\setminus F(y)\ \text{for all }y\in\cB\}=\cA_H$.
Since $c^H\in\cA_H$ and $E(c^H)=H$, we get $\bigcap_{x\in\cA}E(x)=H$,
and maximality again gives $\cB=\cB_H$. The same computation shows
that $H$ is determined by $\xi_H$, so the $\xi_H$ are pairwise
distinct.

\emph{Each $\xi_H$ is a $\Lambda$-cut.} Maximality: by the
description of conets, a net $x$ has every member of $\cB_H$ as a conet
if and only if $E(x)\supseteq\bigcup_{y\in\cB_H}(\R\setminus F(y))$.
For $y\in\cB_H$ we have $\R\setminus F(y)\subseteq H$, while
$c^H\in\cB_H$ and $\R\setminus F(c^H)=H$; so this union is $H$, and
these nets form exactly $\cA_H$. Dually, $y$ is a conet of every member
of $\cA_H$ if and only if
$F(y)\supseteq\bigcup_{x\in\cA_H}(\R\setminus E(x))=\R\setminus H$,
using $c^H\in\cA_H$ and $E(c^H)=H$; so these nets form exactly
$\cB_H$. For (1a), given
$W\in\mathcal P$ fix a finite $C_W$ with $S_{C_W}\subseteq W$. For
$x\in\cA_H$ choose $\lambda_W(x)$ with $x_\lambda<c$ for all
$c\in C_W\cap H$ and $\lambda\ge\lambda_W(x)$; for $y\in\cB_H$ choose
$\mu_W(y)$ with $y_\mu\ge c$ for all $c\in C_W\setminus H$ and
$\mu\ge\mu_W(y)$. Then $(y_\mu,x_\lambda)\in S_{C_W}\subseteq W$. For
(1b), let $\lambda\ge\lambda_U(x)$ and let $W$ be given. Since
$F(c^H)=\R\setminus H$, some term $x'$ of $c^H$ beyond
$\lambda_W(c^H)$ satisfies $x'\ge c$ for all $c\in C_U\setminus H$;
then $x'\in\cA^\xi_W$, and $(x',x_\lambda)\in S_{C_U}$, because
$x_\lambda<c$ for $c\in C_U\cap H$. Dually, since $E(c^H)=H$, some term
$y'$ of $c^H$ beyond $\mu_W(c^H)$ satisfies $y'<c$ for all
$c\in C_U\cap H$, and $(y_\mu,y')\in S_{C_U}$ for $\mu\ge\mu_U(y)$.

Finally, $\cA_H\subseteq\cA_{H'}$ if and only if $H'\subseteq H$, which
gives the order, and the first class of $\varphi(q)$, the nets
$\tau_L$-converging to $q$, is $\cA_{(q,\rightarrow)}$.
\end{proof}

Thus every rational $q$ acquires a new left neighbour $\xi_q^-$ (the
limit of nets increasing to $q$), every irrational $s$ gives rise to
two points $\xi_s^\pm$, and the two end points $\xi_{\pm\infty}$ are
added. Proposition~\ref{prop:pervin} is the special case
$H\in\{\emptyset,\R\}$.

\begin{remark}
The quasi-uniformity $\mathcal{P}(\tau_L)$ is totally bounded, as
every Pervin quasi-uniformity is (on totally bounded quiet
quasi-uniformities see \cite{K90}). Unlike that of $(\Q,\dS)$, its
$\Lambda$-completion is a split extended real line
(Theorem~\ref{thm:pervin-cuts}), and the meet topology of the
completion is indiscrete (Corollary~\ref{cor:pervin-indiscrete}). The Sorgenfrey quasi-metric is not totally bounded.
Its $\Lambda$-completion is $\R$ itself. Thus the topology
$\operatorname{Sk}(\tau_L)=\tau(\dS)$, reached by $\mathcal{P}(\tau_L)$
through its symmetrization and by $\dS$ directly, does not determine
the $\Lambda$-completion, and the choice of the quasi-uniformity is
essential. Theorem~\ref{thm:char} specifies the admissible
quasi-uniformities by the conditions (O), (T), (C), ($\Lambda$) and
(S); these conditions do not determine a unique quasi-uniformity
(Remark~\ref{rem:notunique}).
\end{remark}

% ---------------------------------------------------------------------
\section{The \texorpdfstring{$\Lambda$}{Λ}-completion of an oriented space}\label{sec:skeleton}
% ---------------------------------------------------------------------

In this section, $(X,\le)$ is a linear order and $\U$ is a
$\le$-oriented quasi-uniformity on $X$ satisfying (T), with base
$\mathfrak{B}$ as in Definition~\ref{def:oriented}. Neither
chainability nor countability is assumed until
Theorem~\ref{thm:skeleton}. For $p\in X$ we write
$\cA_p=\cA_{\varphi(p)}$ and $\cB_p=\cB_{\varphi(p)}$ for the classes
of $\varphi(p)$. For a gap $g$ we use $\cA_g$, $\cB_g$ and the canonical
nets of Section~\ref{sec:char}. Recall that a net $(x_a)$ belongs to
$\cA_g$ if $x_a\in R_g$ eventually and, for each $U$, $(l,x_a)\in U$
eventually for some $l\in L_g$; dually for $\cB_g$.

\subsection{Classification of \texorpdfstring{$\Lambda$}{Λ}-cuts}

\begin{lemma}[Position of a conet pair]\label{lem:position}
Let $(y_\beta)_{\beta\in B}$ be a conet of $(x_a)_{a\in A}$. Then exactly
one of the following holds:
\begin{enumerate}
\item there is $p\in X$ with $(x_a)\in\cA_p$ and $(y_\beta)\in\cB_p$;
\item there is a $\U$-close gap $g$ with $(x_a)\in\cA_g$ and
$(y_\beta)\in\cB_g$.
\end{enumerate}
\end{lemma}

\begin{proof}
For $V\in\mathfrak{B}$ fix $a_V$ and $\beta_V$ with $(y_\beta,x_a)\in V$
whenever $a\ge a_V$ and $\beta\ge\beta_V$. In particular
$y_\beta\le x_a$ for such indices. Put
\[
J_V=\{z\in X:\ y_\beta\le z\le x_a\ \text{for some }\beta\ge\beta_V,\ a\ge a_V\}.
\]
Thus $J_V$ is the union of the intervals $[y_\beta,x_a]$,
$\beta\ge\beta_V$, $a\ge a_V$. Any two of these intervals meet, since
$y_\beta\le x_{a'}$ and $y_{\beta'}\le x_a$ give
$\max(y_\beta,y_{\beta'})\le\min(x_a,x_{a'})$; hence $J_V$ is
order-convex. It is also \emph{$V$-small}: if $z\le z'$ lie in $J_V$,
say $y_\beta\le z\le x_a$ and $y_{\beta'}\le z'\le x_{a'}$, then
$y_\beta\le z\le z'\le x_{a'}$ with $(y_\beta,x_{a'})\in V$, because
$\beta\ge\beta_V$ and $a'\ge a_V$, and two applications of convexity
give $(z,x_{a'})\in V$ and then $(z,z')\in V$. Any two of the sets $J_V$ meet: for $\beta$ beyond
$\beta_V,\beta_{V'}$, the point $y_\beta$ lies in both. Moreover
$y_\beta\in J_V$ for $\beta\ge\beta_V$, and $x_a\in J_V$ for
$a\ge a_V$. By (T) and $V$-smallness, at most one point lies in
$\bigcap_V J_V$.

\emph{Case 1: $p\in\bigcap_VJ_V$.} Fix $W_0\in\mathfrak{B}$. We claim
that $x_a\ge p$ for all $a\ge a_{W_0}$. Suppose instead that
$x_a<p$ for some $a\ge a_{W_0}$. By (T) choose $W\in\mathfrak{B}$ with
$(x_a,p)\notin W$, and take $\beta\ge\beta_{W_0},\beta_W$. Then
$y_\beta\le x_a<p$, because $(y_\beta,x_a)\in W_0\subseteq G(\le)$ for
$a\ge a_{W_0}$ and $\beta\ge\beta_{W_0}$; and $y_\beta,p\in J_W$
because $\beta\ge\beta_W$, so $(y_\beta,p)\in W$.
Convexity then gives $(x_a,p)\in W$, a contradiction. Dually,
$y_\beta\le p$ for all $\beta\ge\beta_{W_0}$.

Now let $V\in\mathfrak{B}$. For large $a,\beta$ we have
$y_\beta\le p\le x_a$ and $(y_\beta,x_a)\in V$, so by convexity
$(p,x_a)\in V$ and $(y_\beta,p)\in V$. Thus $(x_a)$
$\tau(\U)$-converges to $p$ and $(y_\beta)$ $\tau(\U^{-1})$-converges
to $p$, which gives (1).

\emph{Case 2: $\bigcap_VJ_V=\emptyset$.} Let
$L=\{z: z<J_V\text{ for some }V\}$ and $R=\{z: z>J_V\text{ for some }V\}$.
Every $z$ misses some convex $J_V$, so $L\cup R=X$. Since the $J_V$
pairwise meet, we have $L<R$ and $L\cap R=\emptyset$.

Fix $W_0$. If $\beta\ge\beta_{W_0}$, then $y_\beta\notin R$. Indeed,
$y_\beta>J_V$ would give $y_\beta>x_a$ for every $a\ge a_V$, whereas
$y_\beta\le x_a$ for every $a\ge a_{W_0}$; an index $a$ beyond both
$a_V$ and $a_{W_0}$ gives a contradiction. Hence $y_\beta\in L$
for $\beta\ge\beta_{W_0}$, and dually $x_a\in R$ for $a\ge a_{W_0}$.
In particular $L\neq\emptyset\neq R$.

Suppose $m=\max L$, say $m<J_{V_1}$. For
$\beta\ge\beta_{V_1},\beta_{W_0}$ we get $y_\beta\in J_{V_1}$, so
$y_\beta>m$ and $y_\beta\in R$. This contradicts $y_\beta\in L$. So
$L$ has no largest element, and dually $R$ has no least element. Thus
$g=(L,R)$ is a gap.

Given $V$, fix $\beta\ge\beta_V,\beta_{W_0}$. Then $l=y_\beta\in L$
and $(l,x_a)\in V$ for $a\ge a_V$, so $(x_a)\in\cA_g$. Dually
$(y_\beta)\in\cB_g$. For $a\ge a_V,a_{W_0}$, the pair
$(y_\beta,x_a)\in V$ has $y_\beta\in L$ and $x_a\in R$, so $g$ is
$\U$-close. This gives (2).

\emph{Exclusiveness} follows from Lemma~\ref{lem:exclusive} below.
\end{proof}

\begin{lemma}\label{lem:exclusive}
A net belongs to at most one of the classes $\cA_p$ $(p\in X)$ and
$\cA_g$ ($g$ a gap). Dually, a net belongs to at most one of the
classes $\cB_p$ and $\cB_g$.
\end{lemma}

\begin{proof}
We treat the first classes; the second ones are dual. In each case we
produce $u<u'$ with $(u,u')\in V$ for every $V\in\mathfrak{B}$,
contradicting (T); in each case $(u,u')\in V$ follows from the
displayed pair in $V$ by convexity of $V$
(Definition~\ref{def:oriented}(b)).
\begin{itemize}
\item $\cA_p\cap\cA_{p'}$ with $p<p'$: eventually $p<p'\le x_a$ and
$(p,x_a)\in V$. Take $u=p$, $u'=p'$.
\item $\cA_p\cap\cA_g$ with $p\in R_g$: choose $r\in R_g$ with $r<p$.
Then $l<r<p\le x_a$ with $(l,x_a)\in V$. Take $u=r$, $u'=p$.
\item $\cA_p\cap\cA_g$ with $p\in L_g$: choose $l'\in L_g$ with $l'>p$.
Then $p<l'<x_a$ with $(p,x_a)\in V$. Take $u=p$, $u'=l'$.
\item $\cA_g\cap\cA_h$ with $L_g\subsetneq L_h$: choose $u<u'$ in
$L_h\setminus L_g$, which is possible since $L_h$ has no largest
element. Then $l<u<u'<x_a$ with $l\in L_g$, $x_a\in R_h$ and
$(l,x_a)\in V$. \qedhere
\end{itemize}
\end{proof}

\begin{proposition}[Classification]\label{prop:classif}
The $\Lambda$-cuts of $(X,\U)$ are exactly the cuts $\varphi(p)$,
$p\in X$, and $\xi_g$, $g$ a $\U$-close gap. They are pairwise
distinct.
\end{proposition}

\begin{proof}
These pairs are $\Lambda$-cuts by \cite[Prop.~3.4]{AG25} and
Lemma~\ref{lem:gapcut}. They are pairwise distinct by
Lemma~\ref{lem:exclusive}, since every first class is non-empty.

Let $\xi=(\cA,\cB)$ be a $\Lambda$-cut, and fix $x^\sharp\in\cA$ and
$y^\sharp\in\cB$. Lemma~\ref{lem:position} applied to $(x^\sharp,y^\sharp)$
gives a position $\pi$ (a point or a close gap). For any $x\in\cA$, the
pair $(x,y^\sharp)$ is a conet pair by (1a). Its position must be $\pi$,
by Lemma~\ref{lem:exclusive} applied to $y^\sharp$. Hence
$\cA\subseteq\cA_\pi$, and likewise $\cB\subseteq\cB_\pi$.

Since $\xi_\pi$ is a $\Lambda$-cut, every member of $\cA_\pi$ has every
member of $\cB_\pi\supseteq\cB$ as a conet. So maximality (2) of $\xi$
gives $\cA_\pi\subseteq\cA$, and dually $\cB_\pi\subseteq\cB$.
\end{proof}

\begin{theorem}[$\Lambda$-completeness and Dedekind completeness]\label{cor:lcompl-oriented}
Let $\U$ be $\le$-oriented and satisfy (T). Then $(X,\U)$ is
$\Lambda$-complete if and only if $(X,\le)$ has no $\U$-close gaps. If
$\U$ is moreover chainable, then $(X,\U)$ is $\Lambda$-complete if and
only if $(X,\le)$ is Dedekind complete.
\end{theorem}

\begin{proof}
If there are no close gaps, every $\Lambda$-cut is some $\varphi(p)$
(Proposition~\ref{prop:classif}); its first class $\tau(\U)$-converges
to $p$ and its second class $\tau(\U^{-1})$-converges to $p$. The
converse is the argument of Step~4 of the proof of
Theorem~\ref{thm:char}, which uses only (O) and Lemma~\ref{lem:gapcut}.
Under (C), every gap is close (same Step~4).
\end{proof}

\subsection{The completion as an ordered space}
Let $X^\sharp=X\sqcup\{\U\text{-close gaps}\}$, ordered in the
Dedekind manner. For $p\in X$ and gaps $g,h$, put $p<g$ if $p\in L_g$;
$g<p$ if $p\in R_g$; and $g<h$ if $L_g\subsetneq L_h$. This is a linear
order extending $\le$. For $\xi\in X^\sharp$ put ${\downarrow}\xi=\{\xi\}$
if $\xi\in X$ and ${\downarrow}\xi=L_\xi$ if $\xi$ is a gap. Dually,
${\uparrow}\xi=\{\xi\}$ or $R_\xi$. For $U\in\mathfrak{B}$ let
\[
U^\sharp=\Delta_{X^\sharp}\cup\{(\xi,\eta):\ \xi<\eta,\ \exists\,d\in{\downarrow}\xi,\
e\in{\uparrow}\eta\ \text{with}\ (d,e)\in U\}.
\]

\begin{lemma}\label{lem:Wstar}
The sets $U^\sharp$, $U\in\mathfrak{B}$, form a base of a quasi-uniformity
$\U^\sharp$ on $X^\sharp$ with the following properties:
\begin{enumerate}
\item each $U^\sharp$ is convex and contained in $G(\le)$, so $\U^\sharp$
is oriented;
\item $U^\sharp\cap(X\times X)=U$;
\item $\U^\sharp$ satisfies (T);
\item if $\U$ is chainable, so is $\U^\sharp$;
\item if $(X,\le)$ is dense, $X$ is order-dense in $X^\sharp$.
\end{enumerate}
\end{lemma}

\begin{proof}
\emph{Convexity.} Let $(\xi,\zeta)\in U^\sharp$ with witnesses $d,e$, and
let $\xi\le\eta\le\zeta$. If $\eta\in X$, then $d\le\eta\le e$ and
convexity of $U$ gives $(d,\eta)\in U$, so $(\xi,\eta)\in U^\sharp$. If
$\eta$ is a gap and $\eta<\zeta$, then $e\in R_\eta$, so $e$ itself is
a witness. The other half is symmetric.

(2) is immediate.

\emph{Transitivity.} Let $V\circ V\subseteq U$ and
$(\xi,\eta),(\eta,\zeta)\in V^\sharp$. If $\xi=\eta$ or $\eta=\zeta$,
then $(\xi,\zeta)$ is one of the two given pairs and lies in
$V^\sharp\subseteq U^\sharp$. Otherwise $\xi<\eta<\zeta$; let the
witnesses be $(d_1,e_1)$ and $(d_2,e_2)$. We show that $(d_1,e_2)\in U$.
\begin{itemize}
\item If $\eta\in X$, then $e_1=\eta=d_2$, and $(d_1,e_2)\in V\circ V$.
\item If $\eta$ is a gap, then $d_1,d_2\in L_\eta$ and
$e_1,e_2\in R_\eta$. If $d_1\le d_2$, convexity gives
$(d_1,d_2)\in V$, and so $(d_1,e_2)\in V\circ V$. If $d_2<d_1$,
convexity of $(d_2,e_2)\in V$ gives $(d_1,e_2)\in V$.
\end{itemize}

\emph{(T).} Let $\xi<\eta$. In each case we find $a<b$ in $X$ with
$\xi\le a<b\le\eta$, such that every pair of witnesses satisfies
$d\le a<b\le e$:
\begin{itemize}
\item if $\xi,\eta\in X$, take $a=\xi$, $b=\eta$;
\item if $\xi=g$ and $\eta\in X$, take $a\in R_g$ with $a<\eta$, and
$b=\eta$;
\item if $\eta=h$ is a gap, the set $\{x\in L_h:x>\xi\}$ is non-empty
(it is $\{x\in L_h:x>p\}$ if $\xi=p\in X$, and $L_h\setminus L_g$ if
$\xi=g$) and has no largest element; take $a<b$ in it.
\end{itemize}
If $(\xi,\eta)\in U^\sharp$ for all $U$, then convexity gives
$(a,b)\in U$ for all $U$, contradicting (T) in $X$.

\emph{(4).} Let $\xi<\eta$ and $U\in\mathfrak{B}$. We first choose
$a\in X$ with $\xi\le a$ and $(\xi,a)\in U^\sharp$. If $\xi\in X$, put
$a=\xi$. If $\xi=g$ is a gap, closeness gives $(l,r)\in U$ with
$l\in L_g$ and $r\in R_g$. If $r\ge\eta$, then $(\xi,\eta)\in U^\sharp$
directly: the witnesses are $l$ and $r$ if $\eta$ is a gap, and $l$
and $\eta$ (by convexity) if $\eta\in X$. Otherwise $r<\eta$,
$(\xi,r)\in U^\sharp$, and we put $a=r$. Dually we choose $b\in X$ with
$b\le\eta$ and $(b,\eta)\in U^\sharp$, unless $(\xi,\eta)\in U^\sharp$
directly; here $b>\xi$ whenever $b\neq\eta$. If $b<a$, then
$\xi<b<a$, convexity of $(\xi,a)\in U^\sharp$ gives
$(\xi,b)\in U^\sharp$, and $\xi,b,\eta$ is a chain. If $a\le b$, join
$a$ to $b$ by a $U$-chain in $X$, using (C) and (2).

\emph{(5).} Use density of $X$ between two points of $X$. Between a gap
$g$ and a larger point $q$, use that $R_g$ has no least element. Between
a point $p$ and a larger gap $h$, use that $L_h$ has no largest
element. Between two gaps $g<h$, use $L_h\setminus L_g\neq\emptyset$.
\end{proof}

\begin{theorem}[The $\Lambda$-completion of an oriented space]\label{thm:oriented}
Let $\U$ be $\le$-oriented and satisfy (T). The map $\iota:X^\sharp\to\Xh$,
$\iota(p)=\varphi(p)$, $\iota(g)=\xi_g$, is a bijection. For every
$U\in\mathfrak{B}$ and every $V\in\mathfrak{B}$ with $V\circ V\subseteq U$,
\[
(\iota\times\iota)^{-1}(\widehat V)\subseteq U^\sharp
\qquad\text{and}\qquad
(\iota\times\iota)(V^\sharp)\subseteq\widehat U .
\]
Hence $\iota$ is a quasi-uniform isomorphism of
$(X^\sharp,\U^\sharp)$ onto the $\Lambda$-completion $(\Xh,\Uh)$.
\end{theorem}

\begin{proof}
Bijectivity is Proposition~\ref{prop:classif}. In this proof we
identify $X^\sharp$ with $\Xh$ via $\iota$. We first record two facts
about the sets $\cA^\xi_W$ of Definition~\ref{def:cut}, obtained from
(1a) applied to particular members of the second class:
\begin{enumerate}
\item[(F1)] If $\xi=\varphi(p)$, then $p\in\cA^\xi_W$ (constant net),
and $\cA^\xi_W\subseteq W[p]$ (use the constant conet $p$).
\item[(F2)] If $\xi=\xi_g$, then $\cA^\xi_W$ contains all $r\in R_g$
below some $r_W\in R_g$ (a tail of the canonical net $x^0$). If
moreover $W\in\mathfrak{B}$, then $(l,x)\in W$ for all
$x\in\cA^\xi_W$ and all $l\in L_g$ above some $l_W$ (a tail of $y^0$);
since $W\subseteq G(\le)$ and $L_g$ has no largest element, this gives
$\cA^\xi_W\subseteq R_g$.
\end{enumerate}
Let $\xi\neq\eta$ in $X^\sharp$. By Lemma~\ref{lem:exclusive},
$\cA_\eta\not\subseteq\cA_\xi$, so only clause (ii) of the definition
of $\Uh$ can apply.

\emph{First inclusion.} Let $(\iota\xi,\iota\eta)\in\widehat V$ and
take $W=V\in\mathfrak{B}$ in clause (ii), with witness
$x_V\in\cA^\xi_V$. By (F1) and
(F2) there is $d\in{\downarrow}\xi$ with $(d,x_V)\in V$. If
$\eta=q\in X$, the constant net gives $(x_V,q)\in V$, hence
$(d,q)\in U$. If $\eta=h$, the canonical net gives $(x_V,r)\in V$ for
all small $r\in R_h$, hence $(d,r)\in U$ with $r\in{\uparrow}h$.

It remains to check that $\xi<\eta$. If $\eta=q\in X$, then
$x_V\le q$; for $\xi=p$ this gives $p\le x_V\le q$, hence $p<q$, and
for $\xi=g$ it gives $q\ge x_V\in R_g$, hence $g<q$. If $\eta=h$, then
$x_V\le r$ for all $r\le r_0$ in $R_h$, for some $r_0\in R_h$; hence
$x_V$ is a lower bound of $R_h$. Since $R_h$ has no least element,
$x_V\notin R_h$, i.e.\ $x_V\in L_h$. For $\xi=p$ this gives $p\le x_V\in L_h$,
hence $p<h$; for $\xi=g$ it gives $x_V\in R_g\cap L_h$, hence
$L_g\subsetneq L_h$, i.e.\ $g<h$. Thus $(\xi,\eta)\in U^\sharp$.

\emph{Second inclusion.} Let $(\xi,\eta)\in V^\sharp$ with $\xi<\eta$
and witnesses $(d,e)\in V$, and let $W$ be given. Choose
$x_W\in\cA^\xi_W$ as follows. If $\xi=p$, let $x_W=p$. If $\xi=g$,
we choose $x_W\in R_g$ with $x_W\le r_W$, which lies in $\cA^\xi_W$ by
(F2): when $\eta=q\in X$, take $x_W<\min(q,r_W)$ in $R_g$; when $\eta=h$
is a gap, take $u\in R_g\cap L_h=L_h\setminus L_g$ and
$x_W=\min(u,r_W)$, which again lies in $R_g\cap L_h$. In all cases $d\le x_W\le e$ and
$x_W<\eta$. Let $(x_\lambda)\in\cA_\eta$.
\begin{itemize}
\item If $\eta=q$, then $(x_W,q)\in V$ by convexity of $(d,q)\in V$,
and $(q,x_\lambda)\in V$ eventually. Hence $(x_W,x_\lambda)\in U$.
\item If $\eta=h$, then eventually $x_\lambda\in R_h$ and
$(l',x_\lambda)\in V$ for some $l'\in L_h$. If $l'\le x_W$, convexity
gives $(x_W,x_\lambda)\in V$. If $x_W<l'$, then $d\le x_W<l'<e$, so
$(x_W,l')\in V$, and $(x_W,x_\lambda)\in V\circ V\subseteq U$.
\end{itemize}
Thus clause (ii) holds, and $(\iota\xi,\iota\eta)\in\widehat U$.
\end{proof}

\begin{remark}
Theorem~\ref{thm:main} is the special case $X=D\subseteq\R$,
$\U=\U_{\dS}$. There, the $\dS$-close gaps of $D$ are exactly the
points of $\Dst\setminus D$.
\end{remark}

Recall the notions of Doitchinov \cite{D88,D91}, in the form of
\cite[Defs.~3.2--3.4]{AG25}. A net is \emph{D-Cauchy} if it has a
conet, and $(X,\U)$ is \emph{D-complete} if every D-Cauchy net
$\tau(\U)$-converges. Two D-Cauchy nets are \emph{equivalent} if they
have exactly the same conets. The space is \emph{quiet} if for
each $U\in\U$ there is $V\in\U$ (\emph{Q-subordinated} to $U$) such
that $(x,x_a)\in V$ for all $a$, $(y_\beta,y)\in V$ for all $\beta$
and $(y_\beta,x_a)\to0$ imply $(x,y)\in U$.

\begin{proposition}[Comparison with Doitchinov's theory]\label{rem:doitchinov}
Let $\U$ be $\le$-oriented and satisfy (T). Then:
\begin{enumerate}
\item $(X,\U)$ is quiet in the sense of Doitchinov \cite{D88,D91} (see
\cite[Def.~3.2]{AG25});
\item for $(x_a)\in\cA_\pi$, where $\pi$ is a point or a $\U$-close gap,
the conets of $(x_a)$ are exactly the members of $\cB_\pi$; hence the
equivalence classes of D-Cauchy nets correspond bijectively to the
points and the $\U$-close gaps, i.e.\ to the $\Lambda$-cuts;
\item the following are equivalent: $(X,\U)$ is D-complete; $(X,\U)$ is
$\Lambda$-complete; $(X,\le)$ has no $\U$-close gaps.
\end{enumerate}
\end{proposition}

\begin{proof}
(1) Let $U\in\mathfrak{B}$ and choose $V\in\mathfrak{B}$ with
$V\circ V\subseteq U$. Suppose that $(x,x_a)\in V$ for all $a$,
$(y_\beta,y)\in V$ for all $\beta$, and $(y_\beta,x_a)\to0$, i.e.\ for
every $W\in\U$ we have $(y_\beta,x_a)\in W$ for all sufficiently large
$a$ and $\beta$. Then $x\le x_a$ and $y_\beta\le y$. Applying this to
$W=G(\le)$, fix $a_0,\beta_0$ with $y_\beta\le x_a$ for all
$a\ge a_0$, $\beta\ge\beta_0$.

If $y<x$, then for each $W\in\mathfrak{B}$ there are $a\ge a_0$ and
$\beta\ge\beta_0$ with $(y_\beta,x_a)\in W$ and
$y_\beta\le y<x\le x_a$; convexity gives $(y,x)\in W$. Hence
$(y,x)\in\bigcap\U=\Delta$, a contradiction. So $x\le y$. If
$x\le y_\beta$ for some $\beta\ge\beta_0$, then
$x\le y_\beta\le x_{a_0}$, convexity of $(x,x_{a_0})\in V$ gives
$(x,y_\beta)\in V$, and $(x,y)\in V\circ V\subseteq U$. Otherwise
$y_{\beta_0}<x\le y$, and convexity of $(y_{\beta_0},y)\in V$ gives
$(x,y)\in V$. Thus $V$ is Q-subordinated to $U$.

(2) If $(y_\beta)$ is a conet of $(x_a)$, Lemma~\ref{lem:position}
gives $\pi'$ with $(x_a)\in\cA_{\pi'}$ and $(y_\beta)\in\cB_{\pi'}$, and
$\pi'=\pi$ by Lemma~\ref{lem:exclusive}. Conversely, every member of
$\cB_\pi$ is a conet of $(x_a)$ by maximality. Hence two D-Cauchy nets
are equivalent if and only if they lie in the same class $\cA_\pi$.

(3) The second and third conditions are equivalent by
Theorem~\ref{cor:lcompl-oriented}. If there are no $\U$-close gaps,
then by Lemma~\ref{lem:position} every D-Cauchy net lies in some
$\cA_p$ and so $\tau(\U)$-converges to $p$. If $g$ is a $\U$-close gap,
the canonical net $x^0$ of $\xi_g$ has the conet $y^0$ and lies in
$\cA_g$; if it $\tau(\U)$-converged to some $p$, it would lie in
$\cA_p\cap\cA_g$, contradicting Lemma~\ref{lem:exclusive}. So $X$ is
not D-complete.
\end{proof}

\begin{remark}\label{rem:doit2}
By Proposition~\ref{rem:doitchinov}, Doitchinov's completion is defined
for all spaces of this section, its points correspond canonically to
those of the $\Lambda$-completion, and the two notions of completeness
agree. For example, in $(\Q,\dS)$ the non-convergent D-Cauchy nets are
exactly the nets in $\cA_s$ for irrational $s$: by
Proposition~\ref{rem:doitchinov}(2) and Proposition~\ref{prop:cuts},
every D-Cauchy net lies in some $\cA_s$, $s\in\R=\Q^*$, and it
converges in $\Q$ exactly when $s\in\Q$. These are the nets
converging to an irrational number from above. What remains open is whether the two completion
quasi-uniformities coincide (Problem~\ref{prob:doit}). The
$\Lambda$-completion is, however, defined for arbitrary quasi-uniform
spaces, and its description by cuts is what makes the explicit
computations of this section possible.
\end{remark}

\subsection{The skeleton theorem}

\begin{theorem}\label{thm:skeleton}
Let $(D,\le)$ be a non-empty countable linear order without end points,
and let
$\mathcal{V}$ be a $\le$-oriented, $T_1$, chainable quasi-uniformity on
$D$. Then its $\Lambda$-completion $(\widehat D,\widehat{\mathcal V})$
has the following properties:
\begin{itemize}
\item it is $\Lambda$-complete;
\item it is oriented by a linear order extending that of $D$;
\item it is $T_1$ and chainable;
\item the topology $\tau(\widehat{\mathcal V})\wedge\tau(\widehat{\mathcal V}^{-1})$
is homeomorphic to $\R$, with $\varphi(D)$ a countable dense subset.
\end{itemize}
\end{theorem}

\begin{proof}
By Theorem~\ref{thm:oriented} we may work with
$(D^\sharp,\mathcal{V}^\sharp)$. Lemma~\ref{lem:Wstar} shows that it is
oriented, $T_1$ and chainable. $D^\sharp$ has no end points: $D$ has
none, and a gap has points of $D$ on both sides. $D$ is dense by
Step~3 of the proof of Theorem~\ref{thm:char}, hence order-dense in
$D^\sharp$, and therefore dense in the order topology. By Steps~1--2 of
that proof, the order topology equals the meet topology.

\emph{$D^\sharp$ is Dedekind complete.} Let $(\mathcal{L},\mathcal{R})$
be a gap of $D^\sharp$, and put $L=\mathcal{L}\cap D$,
$R=\mathcal{R}\cap D$. Both are non-empty, by order-density. If $L$
had a largest element $m$, some $\zeta\in\mathcal{L}$ would satisfy
$\zeta>m$, and order-density would put a point of $D$ in
$(m,\zeta)\subseteq\mathcal{L}$. This is impossible, so $L$ has no
largest element, and dually $R$ has no least element. So $(L,R)$ is a
gap of $D$, and it is close by (C). Hence it is a point $g\in D^\sharp$.
If $g\in\mathcal{L}$, choose $\zeta\in\mathcal{L}$ with $\zeta>g$.
Then the points of $D$ in $(g,\zeta)$ lie in $R\cap\mathcal{L}=\emptyset$,
a contradiction. The case $g\in\mathcal{R}$ is dual.

By Theorem~\ref{cor:lcompl-oriented} applied to
$(D^\sharp,\mathcal{V}^\sharp)$, it is $\Lambda$-complete. All hypotheses
of Theorem~\ref{thm:char}(ii) hold, so the meet topology is
homeomorphic to $\R$.
\end{proof}

\begin{corollary}[Characterization of $\R$ by completion]\label{cor:skeleton}
A topological space is homeomorphic to $\R$ if and only if it is
homeomorphic to $\bigl(\widehat D,\tau(\widehat{\mathcal V})\wedge\tau(\widehat{\mathcal V}^{-1})\bigr)$
for some non-empty countable linear order $D$ without end points
carrying a
$\le$-oriented, $T_1$, chainable quasi-uniformity $\mathcal{V}$. In
particular, every such $(D,\mathcal{V})$ has the same completion up to
homeomorphism. This is a non-symmetric analogue of the statement that
$\R$ is the completion of $\Q$.
\end{corollary}

\begin{proof}
Sufficiency is Theorem~\ref{thm:skeleton}. For necessity, take
$(\Q,\dS)$ and use Corollary~\ref{cor:dense}.
\end{proof}

\begin{remark}\label{rem:notunique}
By Step~3 of the proof of Theorem~\ref{thm:char}, the order of such a
$D$ is dense, so by Cantor's theorem $(D,\le)$ is order-isomorphic to
$(\Q,\le)$. The content of Corollary~\ref{cor:skeleton} is that the
meet topology of the $\Lambda$-completion does not depend, up to
homeomorphism, on the quasi-uniformity $\mathcal{V}$, as long as it is
oriented, $T_1$ and chainable. The completion itself, as a
quasi-uniform space, does depend on $\mathcal{V}$: if $h$ is an order
isomorphism of $\Q$ onto $\Q\cap(0,1)$ and $\mathcal{V}$ is the
quasi-uniformity induced by $(x,y)\mapsto\dS(h(x),h(y))$, the
completion is $((0,1),\dS)$, which is not quasi-uniformly isomorphic to
$(\R,\dS)$. Indeed, an isomorphism $f:(\R,\dS)\to((0,1),\dS)$ would
preserve the order, the only linear order whose graph is an entourage
(Remark~\ref{rem:uniqueorder}). By uniform continuity of $f^{-1}$ there
is $\delta>0$ such that $\dS(f(x),f(y))<\delta$ implies
$\dS(x,y)<1/2$. Since every pair of points of $(0,1)$ is joined by a
chain of at most $\lceil1/\delta\rceil$ steps of length $<\delta$, every
pair $a<b$ in $\R$ would be joined by at most $\lceil1/\delta\rceil$
steps of length $<1/2$, which is impossible for $b-a\ge\lceil1/\delta\rceil/2$.
\end{remark}

\subsection{Linear continua, separability and Suslin's Hypothesis}

A \emph{linear continuum} is a dense, Dedekind complete linear order
with at least two points; equivalently, a linear order with more than
one point whose order topology is connected.

\begin{theorem}\label{thm:continua}
For a non-empty topological space $(X,\tau)$ the following are
equivalent.
\begin{enumerate}
\item[(i)] $\tau$ is the order topology of a linear continuum without
end points.
\item[(ii)] There are a linear order $\le$ on $X$ without end points
and a quasi-uniformity $\U$ on $X$ satisfying (O), (T), (C),
($\Lambda$) and $\tau=\tau(\U)\wedge\tau(\U^{-1})$.
\end{enumerate}
\end{theorem}

\begin{proof}
(ii)$\Rightarrow$(i) is Steps~1--4 of the proof of
Theorem~\ref{thm:char}, which do not use separability.

(i)$\Rightarrow$(ii). Every linearly ordered space is Tychonoff, so
$\tau=\tau_\le$ admits a compatible uniformity $\mathcal{W}$; we use
its symmetric members. For $W\in\mathcal{W}$ put
\[
U_W=\{(x,y): x\le y,\ [x,y]\times[x,y]\subseteq W\}.
\]
Each $U_W$ contains $\Delta$, is contained in $G(\le)$, and is convex,
and $U_{W\cap W'}\subseteq U_W\cap U_{W'}$. If $W'\circ W'\subseteq W$
and $(x,y),(y,z)\in U_{W'}$, then any $u,v\in[x,z]$ either lie in a
common interval $[x,y]$ or $[y,z]$, or are joined through $y$; in
every case $(u,v)\in W'\circ W'\subseteq W$, so $(x,z)\in U_W$. Hence
the sets $U_W$ form a base of a $\le$-oriented quasi-uniformity $\U$.
(T) holds because $\bigcap\mathcal{W}=\Delta$.

For (C), let $a<b$ and $W\in\mathcal{W}$, and choose a symmetric
$W_0\in\mathcal{W}$ with $W_0\circ W_0\subseteq W$. Every $z$ has an
open interval $I_z\ni z$ with $I_z\subseteq W_0[z]$, and then
$I_z\times I_z\subseteq W$. Let $S$ be the set of $t\in[a,b]$ for which
there are $a=t_0<t_1<\dots<t_n=t$ with each $[t_{k-1},t_k]$ contained
in some $I_z$, and let $s=\sup S$, which exists by Dedekind
completeness. Since $I_s$ is an open interval containing $s$, there is
$t\in S$ with $t\in I_s$ (or $t=s=a$), and then every
$t'\in I_s\cap[a,b]$ with $t'\ge t$ belongs to $S$. Hence $s\in S$, and $s=b$, since otherwise
$S$ would contain points above $s$. For the resulting partition,
$[t_{k-1},t_k]^2\subseteq W$, i.e.\ $(t_{k-1},t_k)\in U_W$.

By Steps~1--2 of the proof of Theorem~\ref{thm:char},
$\tau(\U)\wedge\tau(\U^{-1})=\tau_\le=\tau$. Finally, $(X,\le)$ is
Dedekind complete and $\U$ is chainable, so $(X,\U)$ is
$\Lambda$-complete by Theorem~\ref{cor:lcompl-oriented}.
\end{proof}

Thus Theorem~\ref{thm:char} is the separable case of
Theorem~\ref{thm:continua}, combined with Cantor's characterization of
$(\R,\le)$.

\begin{corollary}\label{cor:suslin}
\begin{enumerate}
\item Separability cannot be omitted in Theorem~\ref{thm:char}: the
open long ray satisfies all conditions of Theorem~\ref{thm:char}(ii)
except separability.
\item The statement obtained from Theorem~\ref{thm:char} by replacing
``separable'' with ``satisfies the countable chain condition'' is
equivalent to Suslin's Hypothesis, and is therefore independent of
ZFC \cite{Je67,Te68,ST71}.
\end{enumerate}
\end{corollary}

\begin{proof}
(1) The open long ray, i.e.\ $\omega_1\times[0,1)$ with the
lexicographic order and its least element removed, is a linear
continuum without end points that is not separable; apply
Theorem~\ref{thm:continua}.

(2) Suslin's Hypothesis \cite{Su}, see \cite[Ch.~9]{Je}, states that every linear continuum without end
points whose order topology satisfies the countable chain condition
is order-isomorphic to $\R$. If it holds, then any space as in the
modified statement is, by Theorem~\ref{thm:continua}, such a
continuum, hence homeomorphic to $\R$. If it fails, a Suslin line
exists, i.e.\ a ccc linear continuum without end points that is not
order-isomorphic to $\R$. By Cantor's theorem it is not separable, hence
not homeomorphic to $\R$, and by Theorem~\ref{thm:continua} it
satisfies all conditions of the modified statement.
\end{proof}

% ---------------------------------------------------------------------
\section{Open problems}\label{sec:open}
% ---------------------------------------------------------------------

\begin{problem}\label{prob:doit}
On a $T_1$ oriented space, the points of the $\Lambda$-completion and
of Doitchinov's completion \cite{D91} correspond canonically
(Proposition~\ref{rem:doitchinov}). Is this correspondence an
isomorphism of the completion quasi-uniformities?
\end{problem}

\begin{problem}
Describe the $\Lambda$-completion of an oriented quasi-uniform space
that does not satisfy (T). As Remark~\ref{rem:indep}(3) shows, such a
space can still be $\Lambda$-complete, but the first classes of
distinct $\Lambda$-cuts may then overlap.
\end{problem}

\begin{problem}
Characterize, in the same spirit, the spaces $\R^n$ $(n\ge2)$ and the
circle. Arcs and half-open arcs can be treated as sketched in
Remark~\ref{rem:indep}(5). For the circle,
a cyclic order appears to be a natural replacement for the linear
order, since every point of a space as in Theorem~\ref{thm:char}(ii)
is a cut point.
\end{problem}

\end{document}